\documentclass[journal,twoside,web]{ieeecolor}
\usepackage{bbm}
\usepackage{mathrsfs}
\usepackage{generic}
\usepackage{cite}
\usepackage{amsmath,amssymb,amsfonts}
\usepackage[algo2e,ruled]{algorithm2e}
\usepackage{graphicx}
\usepackage{textcomp}
\usepackage{float}
\usepackage[hidelinks,hypertexnames=false]{hyperref}
\allowdisplaybreaks[4]
\newtheorem{theorem}{Theorem}
\newtheorem{lemma}{Lemma}
\newtheorem{definition}{Definition}

\newtheorem{corollary}{Corollary}

\newtheorem{proposition}{Proposition}
\newtheorem{assumption}{Assumption}

\def\BibTeX{{\rm B\kern-.05em{\sc i\kern-.025em b}\kern-.08em
    T\kern-.1667em\lower.7ex\hbox{E}\kern-.125emX}}
\begin{document}

\title{Reinforcement Learning for Finite-Horizon
Stochastic $H_\infty$ Control of Linear Mean-Field Systems}

\author{Huimin Han, Shaolin Ji
\thanks{This work was supported by the National Key R\&D Program of China
under Grant 2023YFA1008701 and the Key Project of the National Natural
Science Foundation of China under Grant 12431017.
\textit{(Corresponding author: Shaolin Ji.)}}
\thanks{Huimin Han and Shaolin Ji are with the Zhongtai Securities Institute
for Financial Studies, Shandong University, Jinan, Shandong 250100, China
(e-mails: hanhuiminhhm@email.sdu.edu.cn, jsl@sdu.edu.cn).}
}

\maketitle
\thispagestyle{headings}
\begin{abstract}

This paper employs an Actor-Critic off-policy reinforcement learning method to study stochastic $H_\infty$ control problem of mean-field systems with state-, control-, and disturbance-dependent ($(x,u,v)$-dependent) noise in finite horizon. A necessary and sufficient condition for solvability is given in terms of two coupled generalized differential Riccati equations. Unfortunately, when an accurate system model is unavailable or prohibitively expensive to construct, the feedback gains cannot be obtained by directly solving these equations. To address this issue, we propose a model-free off-policy reinforcement learning approach based on an integral policy evaluation identity. The algorithm learns the feedback gains from state and input data. Under exact basis-function representation and a full-column-rank condition, policy evaluation using exact data is equivalent to its model-based counterpart. Under suitable conditions, we establish monotonicity of the inner value matrices, uniform convergence of the inner policy iteration, and local convergence of the outer iteration. Error estimates are also derived for approximate policy evaluation and finite inner iterations.

\end{abstract}
\section{Introduction}
Controlled systems in the real world are often subject to unknown disturbances, which has inspired a series of studies on $H_\infty$ control, such as \cite{basar2008h}, \cite{h2007}.
Meanwhile, problems in real-world typically involve a large number of participants, motivating a body of research on mean-field games, as seen in \cite{lasry2007mean}, \cite{bensoussan2013mean}. The combination of the two is also an important issue across many fields. For example, the robust control problem for the mean-field system formed by system (\ref{xstateequation}) and cost functional \eqref{j} is particularly important in the field of financial optimization, as it accurately describes strategic interactive behaviors.

This paper addresses the model-free $H_{\infty}$ control design for linear mean-field systems over a finite time horizon. Consider system (\ref{xstateequation}), where $u(t)$, $v(t)$, and $z(t)$ denote the control input, external disturbance, and controlled output, respectively.
Let $(\Omega,\mathcal{F},\mathbb{P})$ be a complete probability space on which a standard one-dimensional Brownian motion $\{W(t)\}_{0\leq t \leq T}$ is defined. The augmented natural filtration of $W$ is denoted by $\mathbb{F} = \{\mathcal{F}_t\}_{t\geq 0}.$ The system dynamics are then given by:
\begin{equation}\label{xstateequation}
\left\{
\begin{aligned}
&dx(t)=\left\{A(t)x(t)+\bar{A}(t)\mathbb{E}[x(t)]+B_{2}(t)u(t)+\bar{B}_{2}(t)\right.\\
&\left.\mathbb{E}[u(t)]+
B_{1}(t)v(t)+\bar{B}_{1}(t)\mathbb{E}[v(t)]\right\}dt +\left\{C(t)x(t)\right.\\
&+\bar{C}(t)\mathbb{E}[x(t)]+D_{2}(t)u(t)+\bar{D}_{2}(t)\mathbb{E}[u(t)]+
D_{1}(t)v(t)\\
&\left.+\bar{D}_{1}(t)\mathbb{E}[v(t)]\right\}dW(t),\\
&x(0)=x_{0}, \\
&z(t)=\left(
\begin{array}{l}
M(t) x(t) \\
N(t) u(t)
\end{array}\right),
\end{aligned}
\right.
\end{equation}
where $x_0\in\mathbb R^n$ is deterministic, $T< \infty, t\in[0,T]$, and $N^{\prime}(t) N(t)=I$. All coefficients in (\ref{xstateequation}) constitute deterministic continuous matrices with appropriate dimensions.

The distinctive feature of equation (\ref{xstateequation}) lies in its incorporation of mean-field terms $\mathbb{E}[x(t)]$, $\mathbb{E}[u(t)]$, and $\mathbb{E}[v(t)]$, which fundamentally differentiates it from conventional stochastic differential equations (SDEs). It is well known that the $H_\infty$ control problem can be converted into a two-player zero-sum game, where the controller is considered as one player and the disturbance as the other. Typically, zero-sum game problems for nonlinear systems over a finite time horizon can be solved using the Hamilton-Jacobi-Isaacs (HJI) equation, while linear-quadratic zero-sum game problems are addressed via the differential Riccati equation (DRE). Both of the aforementioned methods require precise knowledge of the system dynamics. For mean-field systems, although existing literature \cite{dth}, \cite{cth} has extensively explored their $H_\infty$ control problems, research on model-free methods for the system (\ref{xstateequation}) remains relatively limited.

Recently, data-driven approaches for solving control and game problems are increasingly gaining attention \cite{li2022stochastic}, \cite{jiang2024online}, \cite{yan2024model}, \cite{wang2020reinforcement}. 
Building upon the necessary and sufficient condition derived for the stochastic $H_{\infty}$ control problem, we developed a reinforcement learning method for the mean-field system described by system (\ref{xstateequation}). By leveraging the corresponding Lyapunov equation, the associated $H_{\infty}$ control solution for mean-field system is obtained in a model-free setting. The proposed method retains the mixed control--disturbance diffusion terms in policy evaluation and improvement.

In our work, we follow the Riccati approach in~\cite{jde} to derive
coupled differential Riccati equations for the $H_\infty$ control design.
Lemma~\ref{lem:feedback-verification} characterizes solvability through
these equations and the stated positive definiteness conditions,
and gives a controller with
disturbance attenuation level $\gamma$.
The corresponding Lyapunov equations are used for policy evaluation,
thereby establishing an Actor-Critic type reinforcement learning method
for the robust control problem of mean-field systems.

The main contributions of this paper are summarised below.
\begin{itemize}
    \item 
    We introduce a reinforcement learning method for mean-field systems, which eliminates reliance on the coefficients of the system dynamics. For the $H_\infty$ control problem of $(x,u,v)$-dependent time-varying mean-field systems, an Actor-Critic type reinforcement learning method is proposed.
    \item 
    By leveraging the Lyapunov equation and the completion-of-squares technique, the approach transforms the system dynamics-dependent method—which obtains optimal control by solving Riccati equations—into a data-driven estimation of gain matrices using collected data under a full-column-rank condition. An integral identity is derived for off-policy evaluation. Using prescribed basis functions and independent symmetric-matrix coordinates, utilizing Kronecker products and vectorization techniques, the policy evaluation problem is reformulated as solving a system of linear regression equations (\ref{equa}). 
    This reformulation fully exploits the properties of symmetric matrices, thereby effectively reducing computational complexity while avoiding dependence on system dynamic parameters.

    \item For fixed disturbance gains, we prove monotonicity of the inner value matrices and uniform convergence of the value matrices and control gains under the stated Riccati solvability and positive definiteness conditions. When the inner problem is solved exactly at each step, local convergence of the outer iteration is established under an additional condition on the mixed control--disturbance diffusion terms. We also derive error estimates for approximate policy evaluation and finite inner iterations.
\end{itemize}
The rest of this paper is organized as follows. Section II formulates the problem and introduces key notations and definitions. 
Section III presents the Riccati equations and the model-based policy iteration. 
An Actor-Critic reinforcement learning algorithm for the mean-field system is presented in Section IV. Convergence and error analysis are presented in Section V, 
followed by numerical simulation 
in Section VI. The paper concludes with final conclusion in Section VII.

\section{Preliminaries}
\subsection{Notations} Let $\mathbb{R}^{n \times m}$ be the set of all $n \times m$ real matrices. Let $\mathbb{R}^n$ be the $n$-dimensional Euclidean space, $\|\cdot\|_F$ is the Frobenius norm, $\|\cdot\|_2$ is the 2-norm for vectors and the induced 2-norm for matrices. Let $\|\cdot\|_{\infty}$ denote the supremum norm of a matrix-valued function, i.e. $\|\Delta\|_{\infty}=\sup _{s\in[0,T]}\left\|\Delta_s\right\|_F$. Let $S^2_{\mathbb F}([0,T];\mathbb R^n)$ denote the space
of continuous adapted processes $X$ satisfying
\[
\mathbb E\sup_{0\le t\le T}|X(t)|^2<\infty.
\]
For $X=[x_1,\ldots,x_m]\in\mathbb R^{n\times m}$, where
$x_i\in\mathbb R^n$ is the $i$-th column, define
$\operatorname{vec}(X)=[x_1^\top,\ldots,x_m^\top]^\top.$ $\otimes$ indicates the Kronecker product. $I_n$ denotes the $n$-dimensional identity matrix. $\mathbb{S}^n$ is the set of all symmetric matrices in $\mathbb{R}^{n \times n}$. For a finite-dimensional normed space $\mathbb H$,
$L^\infty ([0, T], \mathbb{H})$ denotes the space of $\mathbb{H}$-valued, essentially bounded functions on $[0,T]$. For $r>0$ and $X\in\mathbb R^{n\times m}$, define
\[\mathcal B_r(X)=\left\{Y\in\mathbb R^{n\times m}:\|Y-X\|_F<r
\right\}\] and $\overline{\mathcal{B}}_r(X)$ as the closure of $\mathcal{B}_r(X)$. A continuous function $\kappa:[0, a] \rightarrow[0, \infty)$ is said to be a class $\mathcal{K}$ function if it is strictly increasing and $\kappa(0)=0$, and a continuous function $\beta:[0, a] \times[0, \infty) \rightarrow[0, \infty)$ is said to be a class $\mathcal{K} \mathcal{L}$ function if, for each fixed $t$, the mapping $\beta(\cdot, t)$ is a class $\mathcal{K}$ function and, for every fixed $p, \beta(p, t)$ decreases to 0 as $t \rightarrow \infty$.

\subsection{Problem Formulation}
Let $n_u$ and $n_v$ denote the dimensions of the control and disturbance
inputs, respectively. Throughout the paper, the system coefficients are deterministic
and continuous on $[0,T]$, with
$$
A,\bar A,C,\bar C
\in C([0,T];\mathbb R^{n\times n}),
$$$$
B_2,\bar B_2,D_2,\bar D_2
\in C([0,T];\mathbb R^{n\times n_u}),
$$
and
$$
B_1,\bar B_1,D_1,\bar D_1
\in C([0,T];\mathbb R^{n\times n_v}).
$$
Moreover,
$$
M\in C([0,T];\mathbb R^{n\times n}),\quad
N\in C([0,T];\mathbb R^{n\times n_u}),
$$
and $N(t)^\top N(t)=I_{n_u}$ for all $t\in[0,T]$.


In this paper, we consider the following controlled linear mean-field stochastic differential equation (MF-SDE, for short) over a finite horizon $[0,T]$:
\begin{equation}\label{xstateequation2}
\left\{
\begin{aligned}
&dx(t)=\left\{A(t)x(t)+\bar{A}(t)\mathbb{E}[x(t)]+B_{2}(t)u(t)+\bar{B}_{2}(t)\right.\\
&\left.\mathbb{E}[u(t)]+
B_{1}(t)v(t)+\bar{B}_{1}(t)\mathbb{E}[v(t)]\right\}dt +\left\{C(t)x(t)\right.\\
&+\bar{C}(t)\mathbb{E}[x(t)]+D_{2}(t)u(t)+\bar{D}_{2}(t)\mathbb{E}[u(t)]+
D_{1}(t)v(t)\\
&\left.+\bar{D}_{1}(t)\mathbb{E}[v(t)]\right\}dW(t),\\
&x(0)=x_{0}, \\
&z(t)=\left(
\begin{array}{l}
M(t) x(t) \\
N(t) u(t)
\end{array}\right).
\end{aligned}
\right.
\end{equation}


We define the admissible control set
$$
\begin{aligned}
\mathcal{U}_{ad} : =&\{u : [0, T] \times \Omega \rightarrow \mathbb{R}^{n_u}|u \text{ is $\mathbb{F}$-progressively}\\&\text{measurable}, \\&\mathbb{E}\int^T_0|u(s)|^2ds <\infty \},\\
\mathcal{V}_{ad} : =&\{v : [0, T] \times \Omega \rightarrow \mathbb{R}^{n_v}|v \text{ is $\mathbb{F}$-progressively}\\&\text{measurable}, \\&\mathbb{E}\int^T_0|v(s)|^2ds <\infty \}.
\end{aligned}
$$
It is clear that the state Eq. (\ref{xstateequation2}) has a unique solution $x$ for any control pair $(u, v) \in \mathcal{U}_{ad} \times \mathcal{V}_{ad}.$

For $(u,v)\in\mathcal U_{ad}\times\mathcal V_{ad}$,
define
\begin{equation}\label{j}
J_\infty(u,v;0,x_0)
:=
\mathbb E\int_0^T
\left(
|z(t)|^2-\gamma^2|v(t)|^2
\right)\,dt,
\end{equation}
where $z$ is the controlled output of
system~\eqref{xstateequation2}.

Let $\kappa=(L,\widetilde L)$ be a pair of
deterministic continuous feedback gains on $[0,T]$,
and consider the controller
\begin{equation}\label{eq:controller-feedback}
u(t)
=
L(t)\bigl(x(t)-\mathbb E[x(t)]\bigr)
+
\widetilde L(t)\mathbb E[x(t)].
\end{equation}
For $x_0=0$, let $z^{\kappa,v}$ denote the
closed-loop output corresponding to $v\in\mathcal V_{ad}$.
Define the associated perturbation operator by
$\mathcal L_\kappa v=z^{\kappa,v}$, with
\begin{equation}\label{eq:perturbation-operator-norm}
\|\mathcal L_\kappa\|_{[0,T]}
:=
\sup_{\substack{v\in\mathcal V_{ad}\\
                 \|v\|_{L^2}>0}}
\frac{\|z^{\kappa,v}\|_{L^2}}{\|v\|_{L^2}},
\end{equation}
where
\[
\|f\|_{L^2}
:=
\left(
\mathbb E\int_0^T|f(t)|^2\,dt
\right)^{1/2}.
\]

\begin{definition}\label{def}
Let $\gamma>0$. The feedback controller
\eqref{eq:controller-feedback} is called an
$H_\infty$ controller with disturbance attenuation
level $\gamma$ if
\[
\|\mathcal L_\kappa\|_{[0,T]}<\gamma.
\]
The finite-horizon $H_\infty$ control problem is said to be solvable
if such a pair of deterministic continuous gains
$L,\widetilde L$ exists.
\end{definition}


\section{Stochastic \texorpdfstring{$H_\infty$}{H-infinity} control and policy iteration}
In this section, we propose a reinforcement learning (RL) approach to
solve the $H_\infty$ control problem for the MF-SDE~\eqref{xstateequation2}
without prior knowledge of the system dynamics.
The stochastic $H_\infty$ control problem is related to a two-player
zero-sum stochastic differential game~\cite{fleming1989existence,elliott1972values}.
Following the Riccati approach in~\cite{jde}, we give a necessary and
sufficient condition for the $H_\infty$ control problem in
Definition~\ref{def}.
Write $\widehat A=A+\bar A$, $\widehat C=C+\bar C$,
$\widehat B_i=B_i+\bar B_i$, and $\widehat D_i=D_i+\bar D_i$, $i=1,2$.
\begin{lemma}\label{lem:feedback-verification}
Consider the mean-field stochastic system~\eqref{xstateequation2} and
let $\gamma>0$. The $H_\infty$ control problem in Definition~\ref{def}
is solvable if and only if the following DREs admit a solution pair
\[
(P,Q)\in C^1([0,T];\mathbb S^n)\times C^1([0,T];\mathbb S^n)
\]
satisfying the terminal and uniform definiteness conditions for some
$\delta>0$:
\begin{equation}\label{re}
\left\{
\begin{aligned}
&\dot P+PA+A^{\prime}P+C^{\prime}PC+M^{\prime}M-K_2\mathcal S^{-1}K_2^{\prime}\\
&\quad+(K_1-K_2\mathcal S^{-1}\mathcal H)\cdot
 \bigl(\mathcal T
 +\mathcal H^{\prime}\mathcal S^{-1}\mathcal H\bigr)^{-1}\\
&\qquad\cdot
 (K_1-K_2\mathcal S^{-1}\mathcal H)^{\prime}=0,\\
&\mathcal S(P(t))\succeq\delta I_{n_u},\\
&\mathcal T(P(t))\succeq\delta I_{n_v},\\
&P(T)=0,\\[0.5ex]
&\dot Q+Q(A+\bar A)+(A+\bar A)^{\prime}Q+(C+\bar C)^{\prime}P(C+\bar C)\\
&\quad+M^{\prime}M-\widehat K_2
 \widehat{\mathcal S}^{-1}\widehat K_2^{\prime}+
 \bigl(\widehat K_1
 -\widehat K_2\widehat{\mathcal S}^{-1}
  \widehat{\mathcal H}\bigr)\\
&\qquad\cdot
 \bigl(\widehat{\mathcal T}
 +\widehat{\mathcal H}^{\prime}
  \widehat{\mathcal S}^{-1}\widehat{\mathcal H}\bigr)^{-1}\cdot
 \bigl(\widehat K_1
 -\widehat K_2\widehat{\mathcal S}^{-1}
  \widehat{\mathcal H}\bigr)^{\prime}=0,\\
&\widehat{\mathcal S}(P(t))\succeq\delta I_{n_u},\\
&\widehat{\mathcal T}(P(t))\succeq\delta I_{n_v},
\qquad t\in[0,T]\\
&Q(T)=0,
\end{aligned}
\right.
\end{equation}
In this case, $P(t),Q(t)\succeq0$ on $[0,T]$, and the
controller~\eqref{eq:controller-feedback}, with gains
$L,\widetilde L$ below, is an $H_\infty$ controller with disturbance
attenuation level $\gamma$. The associated disturbance feedback gains
$F,\widetilde F$ are also given by:
\begin{equation}\label{form}
\begin{aligned}
L={}&-
 \bigl(\mathcal S
 +\mathcal H\mathcal T^{-1}\mathcal H^{\prime}\bigr)^{-1}\cdot
 \bigl(K_2+K_1\mathcal T^{-1}\mathcal H^{\prime}\bigr)^{\prime},
\\
F={}&
 \bigl(\mathcal T
 +\mathcal H^{\prime}\mathcal S^{-1}\mathcal H\bigr)^{-1}\cdot
 \bigl(K_1-K_2\mathcal S^{-1}\mathcal H\bigr)^{\prime},
\\
\widetilde L={}&-
 \bigl(\widehat{\mathcal S}
 +\widehat{\mathcal H}\widehat{\mathcal T}^{-1}
  \widehat{\mathcal H}^{\prime}\bigr)^{-1}\cdot
 \bigl(\widehat K_2
 +\widehat K_1\widehat{\mathcal T}^{-1}
  \widehat{\mathcal H}^{\prime}\bigr)^{\prime},
\\
\widetilde F={}&
 \bigl(\widehat{\mathcal T}
 +\widehat{\mathcal H}^{\prime}
  \widehat{\mathcal S}^{-1}\widehat{\mathcal H}\bigr)^{-1}\cdot
 \bigl(\widehat K_1
 -\widehat K_2\widehat{\mathcal S}^{-1}
  \widehat{\mathcal H}\bigr)^{\prime}.
\end{aligned}
\end{equation}
where
\begin{equation*}
\begin{aligned}
\mathcal S
&=I+D_2^{\prime}PD_2,\\
\mathcal T
&=\gamma^2I-D_1^{\prime}PD_1,\\
\mathcal H
&=D_2^{\prime}PD_1,\\
K_2
&=PB_2+C^{\prime}PD_2,\\
K_1
&=PB_1+C^{\prime}PD_1,
\end{aligned}
\end{equation*}
and
\begin{equation*}
\begin{aligned}
\widehat{\mathcal S}
&=I+(D_2+\bar D_2)^{\prime}P(D_2+\bar D_2),\\
\widehat{\mathcal T}
&=\gamma^2I
 -(D_1+\bar D_1)^{\prime}P(D_1+\bar D_1),\\
\widehat{\mathcal H}
&=(D_2+\bar D_2)^{\prime}P(D_1+\bar D_1),\\
\widehat K_2
&=Q(B_2+\bar B_2) +(C+\bar C)^{\prime}P(D_2+\bar D_2),\\
\widehat K_1
&=Q(B_1+\bar B_1) +(C+\bar C)^{\prime}P(D_1+\bar D_1).
\end{aligned}
\end{equation*}
\end{lemma}

\begin{proof}
\emph{Necessity.}
We apply Theorems~4.2 and~4.4 in~\cite{jde}. These results require
essentially bounded deterministic state coefficients, bounded
quadratic weights with the prescribed symmetry, and uniform
convexity--concavity of the cost functional. We verify these
requirements for a mean-field LQ game with inputs $(\eta,v)$.
Here $\eta$ is the minimizing player's input and $v$ is the
maximizing player's input, corresponding to $u_1$ and $u_2$
in~\cite{jde}, respectively.

Let $\kappa_0=(L_0,\widetilde L_0)$ satisfy Definition~\ref{def},
and set
\[
u=L_0(x-\mathbb Ex)+\widetilde L_0\mathbb Ex+\eta.
\]
For any admissible pair $(\eta,v)$, substituting this expression
into~\eqref{xstateequation2} gives a state equation admitting a
unique solution $x\in S^2_{\mathbb F}([0,T];\mathbb R^n)$.
Conversely, any admissible $(u,v)$ determines $\eta$ by this formula.
The input matrices remain unchanged, and the state coefficients are
\[
\begin{aligned}
A_0&=A+B_2L_0,& C_0&=C+D_2L_0,\\
\widehat A_0&=\widehat A+\widehat B_2\widetilde L_0,&
\widehat C_0&=\widehat C+\widehat D_2\widetilde L_0,
\end{aligned}
\]
with mean-field coefficients $\widehat A_0-A_0$ and
$\widehat C_0-C_0$. These matrices and the input matrices are
continuous on $[0,T]$, hence essentially bounded as required by
assumption (H1) in~\cite{jde}.

For the cost, write $y=x-\mathbb Ex$ and $m=\mathbb Ex$. At $x_0=0$,
\begin{equation}\label{eq:eta-game-cost}
\begin{aligned}
\widetilde J(\eta,v)
&:=J_\infty(u,v;0,0)\\
&=\mathbb E\int_0^T\bigl[|Mx|^2
 +|L_0y+\widetilde L_0m+\eta|^2-\gamma^2|v|^2\bigr]dt.
\end{aligned}
\end{equation}
In the notation of the quadratic functional in~\cite{jde}, the
state weight is $M^\top M+L_0^\top L_0$ and the additional mean
weight is $\widetilde L_0^\top\widetilde L_0-L_0^\top L_0$.
The $x$--$\eta$ and mean cross weights are $L_0$ and
$\widetilde L_0-L_0$, respectively. The input weights are
$I_{n_u}$ and $-\gamma^2I_{n_v}$; the remaining input and
state--disturbance cross weights, the additional mean input
weights, and the terminal weights are zero. All these weights
are bounded, and the state and input weights are symmetric.
This verifies the weighting requirements of assumption (H2)
in~\cite{jde}.

It remains to verify assumption (H3) in~\cite{jde}, namely that
for some $\alpha>0$ and all admissible inputs,
\begin{equation}\label{eq:eta-game-convex-concave}
\widetilde J(\eta,0)\ge\alpha\|\eta\|_{L^2}^2,
\qquad
\widetilde J(0,v)\le-\alpha\|v\|_{L^2}^2.
\end{equation}
Set $\epsilon=\gamma^2-\|\mathcal L_{\kappa_0}\|_{[0,T]}^2>0$.
When $\eta=0$, Definition~\ref{def} gives
$\widetilde J(0,v)\le-\epsilon\|v\|_{L^2}^2$.
When $v=0$, the zero-initial-state estimate for~\eqref{xstateequation2}
gives $\|x\|_{L^2}\le c_x\|u\|_{L^2}$.
Since $L_0,\widetilde L_0$ are bounded, there is $c_0\ge1$ such that
$\|\eta\|_{L^2}\le c_0\|u\|_{L^2}$. Hence
\[
\widetilde J(\eta,0)
=\|Mx\|_{L^2}^2+\|u\|_{L^2}^2
\ge c_0^{-2}\|\eta\|_{L^2}^2.
\]
Thus~\eqref{eq:eta-game-convex-concave} holds with
$\alpha=\min\{\epsilon,c_0^{-2}\}>0$.

If the zero-state condition is applied on a subinterval $[s,T]$,
extend both inputs by zero before $s$. The state then vanishes
before $s$, and the same constant $\alpha$ applies.

For the game with cost~\eqref{eq:eta-game-cost}, define
\[
\begin{aligned}
\mathscr M&=\begin{pmatrix}
\mathcal S&\mathcal H\\
\mathcal H^\top&-\mathcal T
\end{pmatrix},&
\widehat{\mathscr M}&=\begin{pmatrix}
\widehat{\mathcal S}&\widehat{\mathcal H}\\
\widehat{\mathcal H}^\top&-\widehat{\mathcal T}
\end{pmatrix},\\
\mathscr G_0&=\binom{B_2^\top P+D_2^\top PC_0+L_0}
{B_1^\top P+D_1^\top PC_0},\\
\widehat{\mathscr G}_0&=\binom{\widehat B_2^\top Q
 +\widehat D_2^\top P\widehat C_0+\widetilde L_0}
{\widehat B_1^\top Q+\widehat D_1^\top P\widehat C_0}.
\end{aligned}
\]
By Theorem~4.2 in~\cite{jde}, the first equation below
admits a unique strongly regular solution $P$.
For this $P$, Theorem~4.4 in~\cite{jde} ensures that the second
equation admits a unique solution $Q$:
\begin{equation}\label{eq:eta-game-riccati}
\left\{\begin{aligned}
&\dot P+PA_0+A_0^\top P+C_0^\top PC_0+M^\top M\\
&\qquad+L_0^\top L_0
 -\mathscr G_0^\top\mathscr M^{-1}\mathscr G_0=0,\\
&P(T)=0,\\[0.5ex]
&\dot Q+Q\widehat A_0+\widehat A_0^\top Q
 +\widehat C_0^\top P\widehat C_0+M^\top M\\
&\qquad+\widetilde L_0^\top\widetilde L_0
 -\widehat{\mathscr G}_0^\top\widehat{\mathscr M}^{-1}
  \widehat{\mathscr G}_0=0,\\
&Q(T)=0.
\end{aligned}\right.
\end{equation}
By the strong regularity and the additional inequalities for the
mean coefficients in Theorem~4.2 of~\cite{jde}, we have
\[
\mathcal S,\widehat{\mathcal S}\succeq\delta I_{n_u},
\qquad
\mathcal T,\widehat{\mathcal T}\succeq\delta I_{n_v}
\]
for some $\delta>0$.

In detail, the minimizing input in~\cite{jde} is $\eta$, so its
diagonal input weight is $I_{n_u}$ and that of $v$ is
$-\gamma^2 I_{n_v}$. The diffusion columns in that order are
$D_2,D_1$, and both additional mean input weights are zero.
Definition 4.1 of~\cite{jde} thus gives the lower bound on
$\mathcal S$ and on the negative of the disturbance diagonal
block, namely $\mathcal T$. Equation (4.8) of its Theorem 4.2
gives the same inequalities with $D_2,D_1$ replaced by
$\widehat D_2,\widehat D_1$. Taking the smallest of the four
uniform margins gives $\delta$. Continuity of the coefficients
and of $P$ extends the almost-everywhere inequalities to $[0,T]$.

To reduce~\eqref{eq:eta-game-riccati} to~\eqref{re}, write
\[
\mathscr G=\binom{K_2^\top}{K_1^\top},\quad
\widehat{\mathscr G}=\binom{\widehat K_2^\top}{\widehat K_1^\top},\quad
\mathscr E=\binom{L_0}{0},\quad
\widehat{\mathscr E}=\binom{\widetilde L_0}{0}.
\]
The definitions give
$\mathscr G_0=\mathscr G+\mathscr M\mathscr E$, so
\[
\begin{aligned}
\mathscr G_0^\top\mathscr M^{-1}\mathscr G_0
={}&\mathscr G^\top\mathscr M^{-1}\mathscr G
+\mathscr E^\top\mathscr G+\mathscr G^\top\mathscr E\\
&+\mathscr E^\top\mathscr M\mathscr E.
\end{aligned}
\]
Also,
\[
\begin{aligned}
&PA_0+A_0^\top P+C_0^\top PC_0+L_0^\top L_0\\
&\quad=PA+A^\top P+C^\top PC
 +\mathscr E^\top\mathscr G+\mathscr G^\top\mathscr E
 +\mathscr E^\top\mathscr M\mathscr E.
\end{aligned}
\]
Substituting these identities into the first equation
of~\eqref{eq:eta-game-riccati} gives
\[
\dot P+PA+A^\top P+C^\top PC+M^\top M
-\mathscr G^\top\mathscr M^{-1}\mathscr G=0.
\]
The same identities with hatted matrices reduce the second equation
of~\eqref{eq:eta-game-riccati} to
\[
\begin{aligned}
&\dot Q+Q\widehat A+\widehat A^\top Q+\widehat C^\top P\widehat C
 +M^\top M\\
&\qquad-\widehat{\mathscr G}^\top\widehat{\mathscr M}^{-1}
 \widehat{\mathscr G}=0.
\end{aligned}
\]
Taking Schur complements in $\mathscr M$ and $\widehat{\mathscr M}$
gives~\eqref{re}. The solutions are continuously differentiable
since the coefficients are continuous.

\emph{Sufficiency.}
Let $m=\mathbb Ex$, $y=x-m$, and
$V(t)=\mathbb E[y^\top P(t)y]+m^\top Q(t)m$.
The gains~\eqref{form} solve
$\mathcal S L+\mathcal H F=-K_2^\top$ and
$\mathcal H^\top L-\mathcal T F=-K_1^\top$, and their hatted counterparts.
For arbitrary admissible inputs define
$e_u=u-\mathbb Eu-Ly$, $e_v=v-\mathbb Ev-Fy$,
$\bar e_u=\mathbb Eu-\widetilde Lm$, and
$\bar e_v=\mathbb Ev-\widetilde Fm$.
Applying It\^o's formula, taking expectations, and using~\eqref{re}, we obtain
\begin{equation}\label{eq:feedback-squares}
\begin{aligned}
&J_\infty(u,v;0,x_0)-x_0^\top Q(0)x_0\\
&=\mathbb E\int_0^T\bigl(e_u^\top\mathcal S e_u
 +2e_u^\top\mathcal H e_v-e_v^\top\mathcal T e_v\bigr)dt\\
&\quad+\int_0^T\bigl(\bar e_u^\top\widehat{\mathcal S}\bar e_u
 +2\bar e_u^\top\widehat{\mathcal H}\bar e_v
 -\bar e_v^\top\widehat{\mathcal T}\bar e_v\bigr)dt.
\end{aligned}
\end{equation}
For the controller~\eqref{eq:controller-feedback} with gains~\eqref{form},
$e_u=\bar e_u=0$. Take $x_0=0$ and set
$w=e_v+\bar e_v=v-Fy-\widetilde Fm$. The state equation with both
feedbacks substituted is a bounded linear mean-field equation driven
by $w$. Its finite-horizon estimate gives
$\|x\|_{L^2}\le C_x\|w\|_{L^2}$.
Consequently $\|v\|_{L^2}\le C_v\|w\|_{L^2}$ for a finite $C_v\ge1$,
because $v=w+Fy+\widetilde Fm$. Since $\mathbb Ee_v=0$, \eqref{eq:feedback-squares} gives
\[
\|z\|_{L^2}^2-\gamma^2\|v\|_{L^2}^2
\le-\delta\|w\|_{L^2}^2
\le-\delta C_v^{-2}\|v\|_{L^2}^2.
\]
Therefore, $\|\mathcal L_\kappa\|_{[0,T]}<\gamma$.
Finally, apply the same identity on $[t,T]$ with $v=0$ and the
constructed controller. It gives
$\mathbb E[(x(t)-\mathbb Ex(t))^\top P(t)(x(t)-\mathbb Ex(t))]
+(\mathbb Ex(t))^\top Q(t)\mathbb Ex(t)\ge0$.
Testing with deterministic and zero-mean square-integrable initial
states, respectively, yields $Q(t)\succeq0$ and $P(t)\succeq0$
for $t>0$, and continuity gives the same conclusion at $t=0$.
\end{proof}

Let $k\ge0$ and $j\ge0$ denote the outer and inner iteration
indices, respectively. For fixed $F^k,\widetilde F^k$, evaluating
$L^{k+1,j},\widetilde L^{k+1,j}$ gives $P^{k+1,j+1},Q^{k+1,j+1}$.
Write $P^{k+1},Q^{k+1},L^{k+1},\widetilde L^{k+1}$ for their
inner limits, whose existence is established in Section~\ref{sec:convergence}.
The same It\^o calculation gives the policy-evaluation equations:
\begin{subequations}\label{PE}
\begin{equation}\label{PE-centered}
\left\{
\begin{aligned}
&\dot{P}^{k+1,j+1}+P^{k+1,j+1} (A+B_{2}L^{k+1,j}+B_{1}F^k)+\\
&(A+B_{2}L^{k+1,j}+B_{1}F^k)^{\prime} P^{k+1,j+1}+(C+D_{2}L^{k+1,j}\\
&+D_{1}F^k)^{\prime}P^{k+1,j+1}
(C+D_{2}L^{k+1,j}+D_{1}F^k)\\
& +M^{\prime}M+(L^{k+1,j})^{\prime}L^{k+1,j}-\gamma^2 (F^k)^{\prime}F^k=0,  \\
&P^{k+1,j+1}(T)=0,
\end{aligned}
\right.
\end{equation}
\begin{equation}\label{PE-mean}
\left\{
\begin{aligned}
&\dot{Q}^{k+1,j+1}+Q^{k+1,j+1}[A+\bar{A}+(B_{2}+\bar{B_{2}})(\tilde{L}^{k+1,j})+\\&(B_{1}+\bar{B_{1}})(\tilde{F^k})] + [A+\bar{A}+(B_{2}+\bar{B_{2}})(\tilde{L}^{k+1,j})\\
&+(B_{1}+\bar{B_{1}})(\tilde{F^k})] ^{\prime} Q^{k+1,j+1} + [ C+\bar{C}+\\
&(D_{2}+\bar{D_{2}})\tilde{L}^{k+1,j}+(D_1+\bar{D_1})\tilde{F^k}] ^{\prime} P^{k+1,j+1}\\
&[C+\bar{C}+(D_{2}+\bar{D_{2}})\tilde{L}^{k+1,j}+(D_1+\bar{D_1})\tilde{F^k}]  \\
&+M^{\prime}M+(\tilde{L}^{k+1,j})^{\prime}\tilde{L}^{k+1,j}-\gamma^2 \tilde{F^k}^{\prime}\tilde{F}^k=0,\\
&Q^{k+1,j+1}(T)=0,
\end{aligned}
\right.
\end{equation}
\end{subequations}
and the equations for policy improvement:
\begin{equation}\label{PI-centered}
\begin{aligned}
L^{k+1,j+1}=&-[I+D_2^{\prime} P^{k+1,j+1}D_2]^{-1}\\
&[P^{k+1,j+1}B_2+(C+D_1F^k)^{\prime} P^{k+1,j+1}D_2]^{\prime},\\
F^{k+1}=&[\gamma^2I-D_1^{\prime} P^{k+1}D_1]^{-1}\\
&[P^{k+1}B_1+(C+D_2L^{k+1})^{\prime} P^{k+1}D_1]^{\prime},\\
\end{aligned}
\end{equation}
\begin{equation}\label{PI-mean}
\begin{aligned}
\tilde{L}^{k+1,j+1}=&-[I+(D_2+\bar{D}_2)^{\prime} P^{k+1,j+1}(D_2+\bar{D}_2)]^{-1}\\
&[Q^{k+1,j+1}(B_{2}+\bar{B_{2}})+\{(C+\bar{C})+(D_1+\bar{D}_1)\\
&\tilde{F}^k\}^{\prime}P^{k+1,j+1}(D_2+\bar{D}_2)]^{\prime},\\
\tilde{F}^{k+1}=&[\gamma^2I-(D_1+\bar{D}_1)^{\prime} P^{k+1}(D_1+\bar{D}_1)]^{-1}\\
&[Q^{k+1}(B_{1}+\bar{B_{1}})+\{(C+\bar{C})+(D_2+\bar{D}_2)\\
&\tilde{L}^{k+1}\}^{\prime}P^{k+1}(D_1+\bar{D}_1)]^{\prime}.
\end{aligned}
\end{equation}

For policy evaluation with fixed gains $(L,\widetilde L,F,\widetilde F)$,
let $m=\mathbb Ex$, $y=x-m$, $a=u-\mathbb Eu$,
$b=v-\mathbb Ev$, $\bar u=\mathbb Eu$, and $\bar v=\mathbb Ev$,
where $(x,u,v)$ satisfy~\eqref{xstateequation2}.
For data collection, the initial state may instead be square-integrable
and independent of $W$. In this case, $\mathbb F$ denotes the augmented
filtration generated by $W$ and the initial state.
More generally, the initial state and the behavior inputs may use an
initial sigma field independent of $W$. With the usual augmentation,
$W$ remains Brownian in the enlarged filtration. For each fixed
experimental design, expectations refer to the population generated
under that design, over its initial randomness and Brownian noise.
In particular, the means at both endpoints of a window are drawn
from the same population. The data in~\eqref{para} require records
of both realized inputs $u,v$ and of the state, or access to their
corresponding joint moments. Implementation of the resulting feedback
uses the population state mean under the operating policy.

For $i=1,2$, define
\begin{equation}\label{offpolicy-auxiliaries}
\begin{aligned}
g_i(P)&=B_i^\top P+D_i^\top PC,
&\widehat g_i(P,Q)&=\widehat B_i^\top Q+\widehat D_i^\top P\widehat C,\\
\Omega_{ii}(P)&=D_i^\top PD_i,
&\widehat\Omega_{ii}(P)&=\widehat D_i^\top P\widehat D_i,\\
H(P)&=D_2^\top PD_1,
&\widehat H(P)&=\widehat D_2^\top P\widehat D_1.
\end{aligned}
\end{equation}
Here $g_i=K_i^\top$, $\widehat g_i=\widehat K_i^\top$,
$H=\mathcal H$ and $\widehat H=\widehat{\mathcal H}$,
with $K_i,\widehat K_i,\mathcal H,\widehat{\mathcal H}$ as in
Lemma~\ref{lem:feedback-verification}.
The control and disturbance gains can be computed from
$g_2+HF$ and $g_1+H^\top L$, respectively.

Let $(P,Q)$ be the solution of~\eqref{PE} for the fixed gains
$(L,\widetilde L,F,\widetilde F)$, with iteration indices omitted.
Also set $\mathcal Q_c=M^\top M+L^\top L-\gamma^2F^\top F$ and
$\mathcal Q_m=M^\top M+\widetilde L^\top\widetilde L
-\gamma^2\widetilde F^\top\widetilde F$.
In the following expressions, the auxiliary matrices
in~\eqref{offpolicy-auxiliaries} are evaluated at $(P,Q)$:

\begin{equation}\label{eq:offpolicy-correction}
\begin{aligned}
\mathcal R_c={}&2(a-Ly)^\top g_2y+2(b-Fy)^\top g_1y\\
&+a^\top\Omega_{22}a-(Ly)^\top\Omega_{22}Ly\\
&+b^\top\Omega_{11}b-(Fy)^\top\Omega_{11}Fy\\
&+2a^\top Hb-2(Ly)^\top H(Fy),\\
\mathcal R_m={}&2(\bar u-\widetilde Lm)^\top\widehat g_2m
 +2(\bar v-\widetilde Fm)^\top\widehat g_1m\\
&+\bar u^\top\widehat\Omega_{22}\bar u
 -(\widetilde Lm)^\top\widehat\Omega_{22}(\widetilde Lm)\\
&+\bar v^\top\widehat\Omega_{11}\bar v
 -(\widetilde Fm)^\top\widehat\Omega_{11}(\widetilde Fm)\\
&+2\bar u^\top\widehat H\bar v
 -2(\widetilde Lm)^\top\widehat H(\widetilde Fm).
\end{aligned}
\end{equation}

Writing $y_s=y(s)$ and $m_s=m(s)$, set
$V(s)=\mathbb E[y_s^\top P(s)y_s]+m_s^\top Q(s)m_s$.
Applying It\^o's formula to $y^\top Py$ and differentiating $m^\top Qm$,
then integrating over $[a_0,b_0]\subseteq[0,T]$ and taking expectations,
we obtain from~\eqref{PE} that
\begin{equation}\label{alge}
\begin{aligned}
&V(a_0)-V(b_0)+\int_{a_0}^{b_0}
 (\mathbb E\mathcal R_c+\mathcal R_m)\,ds\\
&\qquad=\int_{a_0}^{b_0}
 (\mathbb E[y^\top\mathcal Q_cy]+m^\top\mathcal Q_mm)\,ds.
\end{aligned}
\end{equation}

For the expectation step in~\eqref{alge}, write
$\sigma_c=Cy+D_2a+D_1b$ and
$\sigma_m=\widehat C m+\widehat D_2\bar u+\widehat D_1\bar v$.
The mixed diffusion contribution has zero expectation since
$\mathbb E\sigma_c=0$ and $\sigma_m$ is deterministic under each
fixed experimental design. The mean square uses $P$ in the diffusion contribution
and $Q$ in the mean drift contribution. The stochastic integral has
zero expectation: its expected maximal absolute value is bounded,
by the Burkholder--Davis--Gundy and Cauchy--Schwarz inequalities,
by a constant times
\[
 (\mathbb E\sup_s|y_s|^2)^{1/2}
 \left(\mathbb E\int_0^T|\sigma_c+\sigma_m|^2\,ds\right)^{1/2}.
\]
Both factors are finite for the stated data collection model.

For any symmetric matrix $D=(d_{ij})\in\mathbb S^d$ and vector
$z\in\mathbb R^d$, define
\begin{equation}\label{eq:symmetric-coordinates}
\begin{aligned}
\operatorname{svec}(D)
&=\big[d_{11},2d_{12},\ldots,2d_{1d},d_{22},2d_{23},\ldots,\\
&\hspace{4em}2d_{d-1,d},d_{dd}\big]^\top,\\
q_d(z)
&=\big[z_1^2,z_1z_2,\ldots,z_1z_d,z_2^2,z_2z_3,\ldots,\\
&\hspace{4em}z_{d-1}z_d,z_d^2\big]^\top.
\end{aligned}
\end{equation}
Then $z^\top Dz=q_d(z)^\top\operatorname{svec}(D)$.
For $G\in\mathbb R^{p\times q}$, $\alpha\in\mathbb R^p$ and
$\beta\in\mathbb R^q$, vectorization gives
\begin{equation}\label{eq:bilinear-vectorization}
\alpha^\top G\beta=(\beta\otimes\alpha)^\top\operatorname{vec}(G).
\end{equation}

Let $\mathcal Z(t)$ denote the ordered collection of matrix-valued
functions defined by~\eqref{PE} and~\eqref{offpolicy-auxiliaries},
where the dependence of the auxiliary matrices on $P$ and $Q$ is
suppressed for notational simplicity:
\begin{equation}\label{eq:block-order}
\begin{aligned}
\mathcal Z=(&P,Q,g_2,g_1,\widehat g_2,\widehat g_1,
\Omega_{22},\Omega_{11},\\
&\widehat\Omega_{22},\widehat\Omega_{11},H,\widehat H).
\end{aligned}
\end{equation}
In the following, $Z$ denotes one component matrix of $\mathcal Z$.
Choose linearly independent continuous basis functions
$\psi_1,\ldots,\psi_R$ with $\psi_r(T)=0$, and approximate each
component by
\begin{equation}\label{eq:basis-expansion}
Z(t)\approx Z_\zeta(t):=\sum_{r=1}^R\psi_r(t)Z_r,
\qquad t\in[0,T],
\end{equation}
where $Z_r$ are constant matrices of the same size and symmetry as $Z$.
Linearly independent continuous piecewise linear functions that
vanish at $T$ satisfy these requirements. Since $P(T)=Q(T)=0$, all matrices
in~\eqref{eq:block-order} vanish at $T$ by~\eqref{offpolicy-auxiliaries};
thus~\eqref{eq:basis-expansion} satisfies their terminal conditions.
The coefficients $Z_r$ are common to all sampling intervals and
experiments in one policy evaluation.

For column vectors $a_1,\ldots,a_s$, define
\[
\operatorname{col}(a_1,\ldots,a_s)
:=\begin{pmatrix}a_1\\ \vdots\\ a_s\end{pmatrix}.
\]
For $P,Q,\Omega_{22},\Omega_{11},\widehat\Omega_{22}$ and
$\widehat\Omega_{11}$, set
$\zeta_Z=\operatorname{col}(\operatorname{svec}(Z_1),\ldots,
\operatorname{svec}(Z_R))$.
For $g_2,g_1,\widehat g_2,\widehat g_1,H$ and $\widehat H$, set
$\zeta_Z=\operatorname{col}(\operatorname{vec}(Z_1),\ldots,
\operatorname{vec}(Z_R))$.
Define
\begin{equation}\label{eq:coefficient-vector}
\begin{aligned}
\zeta=\operatorname{col}(&\zeta_P,\zeta_Q,\zeta_{g_2},\zeta_{g_1},
\zeta_{\widehat g_2},\zeta_{\widehat g_1},\\
&\zeta_{\Omega_{22}},\zeta_{\Omega_{11}},
\zeta_{\widehat\Omega_{22}},\zeta_{\widehat\Omega_{11}},
\zeta_H,\zeta_{\widehat H}).
\end{aligned}
\end{equation}
Let $s_j=j(j+1)/2$ denote the number of independent entries in a
$j\times j$ symmetric matrix. The total number of unknown coefficients is
\begin{equation}\label{eq:column-count}
d_\zeta=R\{2s_n+2n(n_u+n_v)+2s_{n_u}+2s_{n_v}+2n_un_v\}.
\end{equation}

On an interval $[a_0,b_0]\subseteq[0,T]$, define the following data
vectors for $r=1,\ldots,R$:
\begin{equation}\label{para}
\begin{aligned}
\phi_{P,r}&=\psi_r(a_0)\mathbb E q_n(y_{a_0})
 -\psi_r(b_0)\mathbb E q_n(y_{b_0}),\\
\phi_{Q,r}&=\psi_r(a_0)q_n(m_{a_0})-\psi_r(b_0)q_n(m_{b_0}),\\
\phi_{g_2,r}&=2\int_{a_0}^{b_0}\psi_r\mathbb E[y\otimes(a-Ly)]\,ds,\\
\phi_{g_1,r}&=2\int_{a_0}^{b_0}\psi_r\mathbb E[y\otimes(b-Fy)]\,ds,\\
\phi_{\widehat g_2,r}&=2\int_{a_0}^{b_0}\psi_r[m\otimes(\bar u-\widetilde Lm)]\,ds,\\
\phi_{\widehat g_1,r}&=2\int_{a_0}^{b_0}\psi_r[m\otimes(\bar v-\widetilde Fm)]\,ds,\\
\phi_{\Omega_{22},r}&=\int_{a_0}^{b_0}\psi_r\mathbb E[q_{n_u}(a)-q_{n_u}(Ly)]\,ds,\\
\phi_{\Omega_{11},r}&=\int_{a_0}^{b_0}\psi_r\mathbb E[q_{n_v}(b)-q_{n_v}(Fy)]\,ds,\\
\phi_{\widehat\Omega_{22},r}&=\int_{a_0}^{b_0}\psi_r[q_{n_u}(\bar u)-q_{n_u}(\widetilde Lm)]\,ds,\\
\phi_{\widehat\Omega_{11},r}&=\int_{a_0}^{b_0}\psi_r[q_{n_v}(\bar v)-q_{n_v}(\widetilde Fm)]\,ds,\\
\phi_{H,r}&=2\int_{a_0}^{b_0}\psi_r\mathbb E[b\otimes a-(Fy)\otimes(Ly)]\,ds,\\
\phi_{\widehat H,r}&=2\int_{a_0}^{b_0}\psi_r[\bar v\otimes\bar u
 -(\widetilde Fm)\otimes(\widetilde Lm)]\,ds.
\end{aligned}
\end{equation}
Time arguments in the integrands are omitted. For each component $Z$
in~\eqref{eq:block-order}, let
$\phi_Z=\operatorname{col}(\phi_{Z,1},\ldots,\phi_{Z,R})$, and set
\begin{equation}\label{eq:regression-row}
\begin{aligned}
\varphi=\operatorname{col}(&\phi_P,\phi_Q,\phi_{g_2},\phi_{g_1},
\phi_{\widehat g_2},\phi_{\widehat g_1},\\
&\phi_{\Omega_{22}},\phi_{\Omega_{11}},
\phi_{\widehat\Omega_{22}},\phi_{\widehat\Omega_{11}},
\phi_H,\phi_{\widehat H}),\\
\theta={}&\int_{a_0}^{b_0}
 (\mathbb E[y^\top\mathcal Q_cy]+m^\top\mathcal Q_mm)\,ds.
\end{aligned}
\end{equation}
By~\eqref{eq:symmetric-coordinates} and~\eqref{eq:bilinear-vectorization},
substituting the basis expansions into~\eqref{alge} gives
$\varphi^\top\zeta=\theta$ when the representations are exact.

Index the data records by $\ell=1,\ldots,n_{\rm data}$, where each
record uses one experiment and one sampling interval. Let
$\varphi_\ell,\theta_\ell$ be~\eqref{eq:regression-row} computed from
that record. Then
\begin{equation}\label{equa}
\Phi\zeta=\Theta,\qquad
\Phi=\begin{pmatrix}\varphi_1^\top\\\vdots\\
\varphi_{n_{\rm data}}^\top\end{pmatrix},\quad
\Theta=\begin{pmatrix}\theta_1\\\vdots\\\theta_{n_{\rm data}}\end{pmatrix}.
\end{equation}
Here $\Phi\in\mathbb R^{n_{\rm data}\times d_\zeta}$ and
$\Theta\in\mathbb R^{n_{\rm data}}$ are computed from state and input
data, the cost weights, and the current gains.
Denote their numerical estimates by $\Phi_{\rm est},\Theta_{\rm est}$.
The least-squares estimate is
\[
\zeta_{\rm est}=\Phi_{\rm est}^\dagger\Theta_{\rm est},
\]
where $\dagger$ denotes the Moore--Penrose pseudoinverse.

\begin{proposition}\label{prop:data-recovery}
Let $(P,Q)$ solve~\eqref{PE}, and let the auxiliary matrices be
defined by~\eqref{offpolicy-auxiliaries}. Assume that:

\noindent(i) Each matrix-valued function $Z$ in~\eqref{eq:block-order}
admits an exact representation
\[
Z(t)=\sum_{r=1}^{R}\psi_r(t)Z_r,\qquad t\in[0,T],
\]
with constant coefficient matrices $Z_r$.

\noindent(ii) The expectations and integrals
in~\eqref{para}--\eqref{eq:regression-row} are evaluated exactly.

\noindent(iii) The matrix $\Phi$ in~\eqref{equa} satisfies
\begin{equation}\label{eq:rank-condition}
\operatorname{rank}\Phi=d_\zeta,
\end{equation}
where $d_\zeta$ is given by~\eqref{eq:column-count}.

Then~\eqref{equa} has the unique solution $\zeta=\Phi^\dagger\Theta$.
The reconstructed matrices are exactly $(P,Q)$ and the auxiliary
matrices in~\eqref{offpolicy-auxiliaries}.
\end{proposition}
\begin{proof}
Under (i) and (ii), the vector of exact coefficients
in~\eqref{eq:coefficient-vector} satisfies~\eqref{equa}
by~\eqref{alge} and~\eqref{para}. Condition (iii) makes this solution
unique, proving the result.
\end{proof}
The conditions of Proposition~\ref{prop:data-recovery} are required
at every policy evaluation for exact recovery.
If $m,\bar u,\bar v$ vanish in all collection experiments, the
columns for $Q$ and all mean auxiliary blocks in~\eqref{para}
vanish. Increasing the number of sampling windows in these experiments cannot restore the full column rank of $\Phi$.

Substituting the estimates of the auxiliary matrices
in~\eqref{offpolicy-auxiliaries} into~\eqref{PI-centered}
and~\eqref{PI-mean} gives the control updates
\begin{equation}\label{data-control-improvement}
\begin{aligned}
L^+&=-(I+\Omega_{22,\rm est})^{-1}(g_{2,\rm est}+H_{\rm est}F),\\
\widetilde L^+&=-(I+\widehat\Omega_{22,\rm est})^{-1}
 (\widehat g_{2,\rm est}+\widehat H_{\rm est}\widetilde F).
\end{aligned}
\end{equation}
Here $\Omega_{22,\rm est},g_{2,\rm est},H_{\rm est}$ and
$\widehat\Omega_{22,\rm est},\widehat g_{2,\rm est},\widehat H_{\rm est}$
are reconstructed from $\zeta_{\rm est}$ by~\eqref{eq:basis-expansion};
$L^+,\widetilde L^+$ denote the updated control gains.
The final disturbance update is
\begin{equation}\label{PI-disturbance}
\begin{aligned}
F^+&=(\gamma^2I-\Omega_{11,\rm est})^{-1}
 (g_{1,\rm est}+H_{\rm est}^\top L_{\rm ret}),\\
\widetilde F^+&=(\gamma^2I-\widehat\Omega_{11,\rm est})^{-1}
 (\widehat g_{1,\rm est}+\widehat H_{\rm est}^\top\widetilde L_{\rm ret}).
\end{aligned}
\end{equation}
Here $L_{\rm ret}$ and $\widetilde L_{\rm ret}$ are the control gains
returned by the inner iteration. The auxiliary blocks are evaluated
under these gains and the current disturbance gains.

\section{Actor-Critic Algorithm}
To apply the least-squares method, choose $N_t$ sampling intervals of length
$\Delta t=T/N_t$ and the sampling instants
\[
t_i=i\Delta t,\qquad i=0,\ldots,N_t.
\]
The time-varying matrix functions are approximated by the continuous
basis functions introduced above.

The expectations and integrals in the data matrices cannot be obtained
exactly. In practice, we use sample averages to approximate expectations
and numerical sums to approximate integrals. For each experiment, collect
$K$ sample paths $x^{(\ell)}$, $\ell=1,\ldots,K$, and estimate the mean by
\[
m_{\rm est}(t)=\frac1K\sum_{\ell=1}^Kx^{(\ell)}(t).
\]
The centered state samples are $x^{(\ell)}(t)-m_{\rm est}(t)$, and the input means
and centered samples are computed in the same way. To approximate an integral, divide $[t_i,t_{i+1}]$ into $n_i$
subintervals with endpoints $t_i=t_{i,0}<\cdots<t_{i,n_i}=t_{i+1}$.
For an integrand $f$ computed from the samples, use
\[
\begin{aligned}
&\mathbb E\int_{t_i}^{t_{i+1}} f(s)\,ds\\
&\quad\approx\frac1K\sum_{\ell=1}^K\sum_{r=1}^{n_i}
 f^{(\ell)}(t_{i,r})(t_{i,r}-t_{i,r-1}).
\end{aligned}
\]
The integrals in~\eqref{para} and~\eqref{eq:regression-row} are approximated in this way. When several
experiments with different initial distributions and exploration inputs
are used, the mean in each experiment is computed from its own sample
paths. Collect enough data to satisfy~\eqref{eq:rank-condition}, and
check the conditioning of the resulting regression matrix. The effects
of sampling, integration, and basis approximation errors are analyzed
in Section~\ref{sec:convergence}.

We can now present Algorithm~\ref{alg}. Let $\epsilon,\epsilon_1>0$
be the stopping tolerances, and let $k_{\max}$ and $J_k$ be the maximum
numbers of outer and inner iterations, respectively.

\begin{algorithm2e}[t]
\caption{Model-Free RL Algorithm}\label{alg}
\KwIn{State and input data; preselected linearly independent continuous
basis functions $\psi_1,\ldots,\psi_R$ satisfying $\psi_r(T)=0$ for
$r=1,\ldots,R$; initial gains
$L^{1,0},\widetilde L^{1,0},F^0,\widetilde F^0$ satisfying the
local convergence conditions; $\epsilon,\epsilon_1$, $k_{\max}$,
and $J_k$.}
Set $k=0$. Compute the sample moments for all experiments and
sampling intervals\;
\Repeat{($\|F^k-F^{k-1}\|_\infty\le\epsilon$ and
$\|\widetilde F^k-\widetilde F^{k-1}\|_\infty\le\epsilon$)
or $k\ge k_{\max}$}{
Set $j=0$. For $k\ge1$, initialize
$(L^{k+1,0},\widetilde L^{k+1,0})$ with the control gains returned
by the preceding outer iteration\;
\Repeat{($j\ge1$ and both successive control-gain differences
are at most $\epsilon_1$ in the supremum norm) or $j\ge J_k$}{
Construct~\eqref{equa} for
$(L^{k+1,j},\widetilde L^{k+1,j},F^k,\widetilde F^k)$.
Check rank and conditioning, and solve for the evaluation matrices\;
Check positive definiteness of the matrices in the control update.
Compute $(L^{k+1,j+1},\widetilde L^{k+1,j+1})$
by~\eqref{data-control-improvement}\;
Set $j=j+1$\;
}
Set $(L_{\rm ret},\widetilde L_{\rm ret})=
(L^{k+1,j},\widetilde L^{k+1,j})$ and evaluate these gains with
$(F^k,\widetilde F^k)$, using the same rank and conditioning checks\;
Check positive definiteness of all four update matrices\;
Compute $(F^{k+1},\widetilde F^{k+1})$ by~\eqref{PI-disturbance}\;
Set $k=k+1$\;
}
\Return{The control gains, their final evaluation, and the updated
disturbance gains.}
\end{algorithm2e}

All updates are performed under the full-column-rank and positive
definiteness conditions stated above. The finite numbers of inner
iterations are included in the error analysis of
Theorem~\ref{thm:inexact}.

\section{Convergence Analysis}\label{sec:convergence}
We first analyze the convergence of policy iteration~\eqref{PE}--\eqref{PI-mean} with exact policy evaluation. Approximate policy evaluation is treated below.
The notation is the same as in the algorithm: $k$ is the outer
iteration index and $j$ is the inner iteration index. For a fixed
$k$, the disturbance gains are $F^k,\widetilde F^k$ throughout the
inner loop. Evaluation of $L^{k+1,j},\widetilde L^{k+1,j}$ produces
$P^{k+1,j+1},Q^{k+1,j+1}$, followed by the control improvement.
We write the inner limits as
$P^{k+1,*},Q^{k+1,*},L^{k+1,*},\widetilde L^{k+1,*}$.
Thus $P^{k+1}=P^{k+1,*}$ and $Q^{k+1}=Q^{k+1,*}$ in the outer
loop. The final Riccati solution is denoted by $P^*,Q^*$. The gains
$L^*,\widetilde L^*,F^*,\widetilde F^*$ are given by~\eqref{form}
at this solution.
There is no evaluated $P^{k+1,0}$ or $Q^{k+1,0}$ in Algorithm~\ref{alg};
monotonicity therefore starts at the first evaluation, $j=1$.

For a matrix $Z$, $\operatorname{Sym}(Z)=Z+Z^\top$.
Matrix inequalities are in the positive semidefinite order, and
convergence below is uniform on $[0,T]$. 

\begin{lemma}\label{lem:comparison}
Let $A_c,C_c,Z$ be continuous matrix functions, with $Z$ symmetric. If $Y\in C^1([0,T];\mathbb S^n)$, $Y(T)=0$, and
\begin{equation}\label{eq:lyapunov-comparison}
 \dot Y+A_c^\top Y+YA_c+C_c^\top YC_c+Z=0,
 \qquad Z(t)\succeq0,
\end{equation}
then $Y(t)\succeq0$ for every $t\in[0,T]$. The same conclusion holds for a deterministic Lyapunov equation, with $C_c=0$.
\end{lemma}
\begin{proof}
For fixed $t$, let $\Gamma(s)$ solve 
\[
\left\{
\begin{aligned}
d\Gamma(s)
 &=A_c(s)\Gamma(s)\,ds
   +C_c(s)\Gamma(s)\,dW(s),
   \quad s\in[t,T],\\
\Gamma(t)&=I.
\end{aligned}
\right.
\] Apply It\^o's formula to $\Gamma(s)^\top Y(s)\Gamma(s)$ and integrate from $t$ to $T$. Boundedness and the finite-horizon second-moment estimate imply that the stochastic integral has zero expectation, by localization if necessary. Hence
\begin{equation}\label{eq:lyapunov-representation}
 Y(t)=\mathbb E\int_t^T\Gamma(s)^\top Z(s)\Gamma(s)\,ds\succeq0.
\end{equation}
The deterministic case follows by setting $C_c=0$ in~\eqref{eq:lyapunov-representation}.
\end{proof}

Recall the auxiliary matrices in~\eqref{offpolicy-auxiliaries} and
write the definiteness matrices in Lemma~\ref{lem:feedback-verification} as
\[
\begin{aligned}
\mathcal S(P)&=I+\Omega_{22}(P),&
\widehat{\mathcal S}(P)&=I+\widehat\Omega_{22}(P),\\
\mathcal T(P)&=\gamma^2I-\Omega_{11}(P),&
\widehat{\mathcal T}(P)&=\gamma^2I-\widehat\Omega_{11}(P).
\end{aligned}
\]
Time arguments are omitted when no confusion arises.

Fix the outer index $k$. The disturbance gains are $F^k,\widetilde F^k$. The fixed-disturbance Riccati equations are obtained by substituting
\begin{equation}\label{eq:fixed-disturbance-gains}
\begin{aligned}
L^{k+1,*}&=-\mathcal S(P^{k+1,*})^{-1}\\
 &\quad\cdot[g_2(P^{k+1,*})+H(P^{k+1,*})F^k],\\
\widetilde L^{k+1,*}&=-\widehat{\mathcal S}(P^{k+1,*})^{-1}\\
 &\quad\cdot[\widehat g_2(P^{k+1,*},Q^{k+1,*})
       +\widehat H(P^{k+1,*})\widetilde F^k]
\end{aligned}
\end{equation}
into the evaluation equations. Explicitly,
\begin{equation}\label{eq:fixed-disturbance-riccati}
\left\{\begin{aligned}
&\dot P^{k+1,*}+P^{k+1,*}A_{L^{k+1,*},F^k}
 +A_{L^{k+1,*},F^k}^\top P^{k+1,*}\\
 &+C_{L^{k+1,*},F^k}^\top P^{k+1,*}C_{L^{k+1,*},F^k}
 +M^\top M\\
 &+(L^{k+1,*})^\top L^{k+1,*}-\gamma^2(F^k)^\top F^k=0,\\
&P^{k+1,*}(T)=0,\\
&\dot Q^{k+1,*}
 +Q^{k+1,*}\widehat A_{\widetilde L^{k+1,*},\widetilde F^k}+\widehat A_{\widetilde L^{k+1,*},\widetilde F^k}^\top Q^{k+1,*}\\
 &+\widehat C_{\widetilde L^{k+1,*},\widetilde F^k}^\top
 P^{k+1,*}\widehat C_{\widetilde L^{k+1,*},\widetilde F^k}+M^\top M\\
 &+(\widetilde L^{k+1,*})^\top\widetilde L^{k+1,*}
 -\gamma^2(\widetilde F^k)^\top\widetilde F^k=0,\\
 &Q^{k+1,*}(T)=0,
\end{aligned}\right.
\end{equation}
where
\[
\begin{aligned}
A_{L,F}
&=A+B_2L+B_1F,\\
C_{L,F}
&=C+D_2L+D_1F,\\
\widehat A_{\widetilde L,\widetilde F}
&=A+\bar A+(B_2+\bar B_2)\widetilde L
 +(B_1+\bar B_1)\widetilde F,\\
\widehat C_{\widetilde L,\widetilde F}
&=C+\bar C+(D_2+\bar D_2)\widetilde L
 +(D_1+\bar D_1)\widetilde F.
\end{aligned}
\]


For fixed disturbance gains $F^k$ and $\widetilde F^k$, we impose the following assumption on the solvability of~\eqref{eq:fixed-disturbance-riccati}.
\begin{assumption}\label{ass:inner}
The fixed disturbance gains $F^k,\widetilde F^k$ and the initial controller gains $L^{k+1,0},\widetilde L^{k+1,0}$
are bounded and continuous on $[0,T]$. Equation~\eqref{eq:fixed-disturbance-riccati} admits a unique solution
\[
(P^{k+1,*},Q^{k+1,*})
\in C^1([0,T];\mathbb S^n)
\times C^1([0,T];\mathbb S^n).
\]
Moreover, there exists a constant $\delta_u>0$ such that, for all $t\in[0,T]$,
\[
\begin{aligned}
\mathcal S(P^{k+1,*})(t)\succeq \delta_u I_{n_u},\quad
\widehat{\mathcal S}(P^{k+1,*})(t) \succeq \delta_u I_{n_u}.
\end{aligned}
\]
\end{assumption}


\subsection{Convergence of the Inner Loop}
\begin{theorem}[Inner-loop convergence]\label{thm:inner-convergence}
Under Assumption~\ref{ass:inner}, the inner policy iteration~\eqref{PE}--\eqref{PI-mean} with exact policy evaluation
has the following properties for each fixed $k$.

\noindent(1) Every evaluation and control update is well defined.
For all $j\ge0$, the gains
$(L^{k+1,j},\widetilde L^{k+1,j},F^k,\widetilde F^k)$ yield a unique state process in $S^2_{\mathbb F}$. Moreover, for all $t\in[0,T]$, and $j\ge0$,
\[
\begin{aligned}
\mathcal S(P^{k+1,j+1})(t)\succeq\delta_u I,\quad
\widehat{\mathcal S}(P^{k+1,j+1})(t)\succeq\delta_u I.
\end{aligned} 
\]
\noindent(2) For all $t\in[0,T]$,
\begin{equation}\label{eq:inner-monotonicity}
\begin{aligned}
P^{k+1,1}(t)&\succeq P^{k+1,2}(t)\succeq\cdots\succeq P^{k+1,*}(t),\\
Q^{k+1,1}(t)&\succeq Q^{k+1,2}(t)\succeq\cdots\succeq Q^{k+1,*}(t).
\end{aligned}
\end{equation}

\noindent(3) The value matrices and controller gains converge uniformly on $[0,T]$:
\begin{equation}\label{eq:inner-limits-original}
\begin{aligned}
\lim_{j\to\infty}P^{k+1,j+1}&=P^{k+1,*},&
\lim_{j\to\infty}Q^{k+1,j+1}&=Q^{k+1,*},\\
\lim_{j\to\infty}L^{k+1,j+1}&=L^{k+1,*},&
\lim_{j\to\infty}\widetilde L^{k+1,j+1}&=\widetilde L^{k+1,*}.
\end{aligned}
\end{equation}
\end{theorem}
\begin{proof} (1) For any bounded continuous control gain pair $(L,\widetilde L)$, let $P^L$ and $Q^L$ denote the corresponding solution matrices of the policy-evaluation equations~\eqref{PE}, with the disturbance gains $(F^k,\widetilde F^k)$ fixed. By~\eqref{eq:fixed-disturbance-gains}, we have 
$g_2(P^{k+1,*})+H(P^{k+1,*})F^k
=-\mathcal S(P^{k+1,*})L^{k+1,*}.$ And we have 
\begin{equation}\label{eq:matrix-square}
\begin{aligned}
&L^\top \mathcal S(P^{k+1,*})L
 -\operatorname{Sym}(L^\top \mathcal S(P^{k+1,*})L^{k+1,*})\\
&\quad+(L^{k+1,*})^\top \mathcal S(P^{k+1,*})L^{k+1,*}\\
&=(L-L^{k+1,*})^\top \mathcal S(P^{k+1,*})(L-L^{k+1,*}).
\end{aligned}
\end{equation}
 Subtracting \eqref{eq:fixed-disturbance-riccati} from the policy-evaluation equations and using~\eqref{eq:fixed-disturbance-gains}, therefore gives, with $E=P^L-P^{k+1,*}$ and $\widehat E=Q^L-Q^{k+1,*}$,
\begin{equation}\label{eq:lower-bound-comparison}
\left\{\begin{aligned}
&\dot E+EA_{L,F^k}+A_{L,F^k}^\top E+C_{L,F^k}^\top EC_{L,F^k}\\
 &+(L-L^{k+1,*})^\top \mathcal S(P^{k+1,*})(L-L^{k+1,*})=0,\\
 &E(T)=0,\\
&\dot{\widehat E}+\widehat E\widehat A_{\widetilde L,\widetilde F^k}
 +\widehat A_{\widetilde L,\widetilde F^k}^\top\widehat E+\widehat C_{\widetilde L,\widetilde F^k}^\top E\widehat C_{\widetilde L,\widetilde F^k}\\
 &+(\widetilde L-\widetilde L^{k+1,*})^\top\widehat{\mathcal S}(P^{k+1,*})
 (\widetilde L-\widetilde L^{k+1,*})=0,\\
 &\widehat E(T)=0.
\end{aligned}\right.
\end{equation}
By Lemma~\ref{lem:comparison}, we have $E\succeq0$ and $\widehat E\succeq0$. In particular $P^L\succeq P^{k+1,*}$ and $Q^L\succeq Q^{k+1,*}$. It follows that
\begin{equation*}
\begin{aligned}
&\mathcal S(P^L)\succeq \mathcal S(P^{k+1,*})\succeq\delta_u I,
\\&\widehat{\mathcal S}(P^L)\succeq\widehat{\mathcal S}(P^{k+1,*})\succeq\delta_u I.
\end{aligned}
\end{equation*}
The first evaluation exists as a linear terminal-value system, and these inequalities make its improvement well defined. Induction proves that all subsequent evaluations and improvements exist. Each individual gain is bounded and continuous; hence the associated finite-horizon state is square integrable.

(2) Let $\Delta P^{k+1,j}=P^{k+1,j}-P^{k+1,j+1}$, $\Delta Q^{k+1,j}=Q^{k+1,j}-Q^{k+1,j+1}$ for $j\geq1$. Define
\begin{equation}
\begin{aligned}
&A_{L^{k+1,j},F^k}=A+B_2L^{k+1,j}+B_1F^k,\\
&C_{L^{k+1,j},F^k}=C+D_2L^{k+1,j}+D_1F^k,\\
&\widehat A_{\widetilde L^{k+1,j},\widetilde F^k}=\widehat A+\widehat B_2\widetilde L^{k+1,j}+\widehat B_1\widetilde F^k,\\
&\widehat C_{\widetilde L^{k+1,j},\widetilde F^k}=\widehat C+\widehat D_2\widetilde L^{k+1,j}+\widehat D_1\widetilde F^k,\\
&Z^{k+1,j}=(L^{k+1,j-1}-L^{k+1,j})^\top \mathcal S(P^{k+1,j})\\
 &\quad\cdot(L^{k+1,j-1}-L^{k+1,j}),\\
&\widetilde Z^{k+1,j}=(\widetilde L^{k+1,j-1}-\widetilde L^{k+1,j})^\top\widehat{\mathcal S}(P^{k+1,j})\\
 &\quad\cdot(\widetilde L^{k+1,j-1}-\widetilde L^{k+1,j}).
\end{aligned}
\end{equation}
Subtracting two successive policy-evaluation equations
in~\eqref{PE}, using the policy-improvement formulas
\eqref{PI-centered}--\eqref{PI-mean}, and completing the squares
as in~\eqref{eq:matrix-square}, we obtain
\begin{equation}\label{eq:adjacent-evaluation-difference}
\left\{\begin{aligned}
&\dot{\Delta P^{k+1,j}}+\Delta P^{k+1,j}A_{L^{k+1,j},F^k}+A_{L^{k+1,j},F^k}^\top\Delta P^{k+1,j}\\
 &+C_{L^{k+1,j},F^k}^\top\Delta P^{k+1,j}C_{L^{k+1,j},F^k}+Z^{k+1,j}=0,\\
 &\Delta P^{k+1,j}(T)=0,\\
&\dot{\Delta Q^{k+1,j}}+\Delta Q^{k+1,j}\widehat A_{\widetilde L^{k+1,j},\widetilde F^k}+\widehat A_{\widetilde L^{k+1,j},\widetilde F^k}^\top\Delta Q^{k+1,j}\\
 &+\widehat C_{\widetilde L^{k+1,j},\widetilde F^k}^\top\Delta P^{k+1,j}\widehat C_{\widetilde L^{k+1,j},\widetilde F^k}+\widetilde Z^{k+1,j}=0,\\
 &\Delta Q^{k+1,j}(T)=0.
\end{aligned}\right.
\end{equation}
Both $Z^{k+1,j}$ and $\widetilde Z^{k+1,j}$ are nonnegative. Applying Lemma~\ref{lem:comparison} in the order $\Delta P^{k+1,j}$, then $\Delta Q^{k+1,j}$, proves monotonicity. The lower bounds were already proved in \eqref{eq:lower-bound-comparison}, establishing \eqref{eq:inner-monotonicity}.

(3) The order intervals between $P^{k+1,*}$ and $P^{k+1,1}$, and between $Q^{k+1,*}$ and $Q^{k+1,1}$, are uniformly bounded on the compact time interval. Hence $P^{k+1,j},Q^{k+1,j}$ are uniformly bounded. The improvement formulas and the common inverse bound $\delta_u^{-1}$ then bound all gains uniformly, including the given initial gains. Equation~\eqref{PE} gives uniform bounds on $\dot P^{k+1,j},\dot Q^{k+1,j}$, so these sequences are equicontinuous.

For each fixed $t$ and $z\in\mathbb R^n$, the scalar sequence
$z^\top P^{k+1,j}(t)z$ is nonincreasing and bounded below, and hence
converges. In particular, taking $z=e_a$, where $e_a$ is the $a$th
standard basis vector, gives convergence of each diagonal entry.
For $a\ne b$, the identity
\[
\begin{aligned}
2e_a^\top P^{k+1,j}(t)e_b
={}&(e_a+e_b)^\top P^{k+1,j}(t)(e_a+e_b)\\
&-e_a^\top P^{k+1,j}(t)e_a
-e_b^\top P^{k+1,j}(t)e_b
\end{aligned}
\]
gives convergence of the off-diagonal entries. Thus
$P^{k+1,j}(t)$ has a limit for every $t$. The same argument applies
to $Q^{k+1,j}(t)$.

The sequences are uniformly bounded and equicontinuous, so the
Arzel\`a--Ascoli theorem gives a subsequence converging uniformly on
$[0,T]$ to a continuous pair $(\bar P,\bar Q)$. This pair must equal
the pointwise limits obtained above. To see that the whole sequences
converge uniformly, suppose otherwise. Then, for some $\varepsilon>0$,
a subsequence remains at least $\varepsilon$ away from $(\bar P,\bar Q)$
in the supremum norm. Applying the same theorem to this subsequence
gives a further uniformly convergent subsequence. Its limit must again
be $(\bar P,\bar Q)$, which is a contradiction.

By the uniform positive definiteness of the matrices in the gain updates,
matrix inversion is uniformly continuous on the bounded set under
consideration. It follows from the policy-improvement formulas that
the gains have uniform limits $(\bar L,\bar{\widetilde L})$. Write \eqref{PE} as an integral from $t$ to $T$ and pass to the limit using the uniform bounds. The limit satisfies the evaluation equations and its own minimizing feedback formula. Substitution gives precisely \eqref{eq:fixed-disturbance-riccati}; also $\mathcal S(\bar P),\widehat{\mathcal S}(\bar P)\succeq\delta_u I$. Uniqueness identifies $(\bar P,\bar Q)$ with $(P^{k+1,*},Q^{k+1,*})$ and the gains with \eqref{eq:fixed-disturbance-gains}. This proves uniform convergence.
\end{proof}

 \subsection{Convergence of the Outer Loop}
We analyze the disturbance update of Algorithm 1. For each outer iteration, the inner loop is solved with the disturbance gains $(F^k,\widetilde F^k)$ fixed. The resulting control gains
$(L^{k+1,*},\widetilde L^{k+1,*})$ are then used in~\eqref{PI-disturbance} to update the disturbance gains, with exact evaluation blocks.

By Lemma~\ref{lem:feedback-verification}, solvability of the
$H_\infty$ control problem guarantees the Riccati solution required
below. The diffusion coupling bound is an additional condition
for convergence of the iteration.

\begin{assumption}[Riccati solution and diffusion coupling]
\label{ass:outer-regular}
The coefficients are bounded and continuous. Equation~\eqref{re}
has a bounded continuously differentiable nonnegative solution
$P^*,Q^*$ such that, for some $\delta_v>0$,
\[
\mathcal T(P^*)\succeq\delta_v I,\qquad
\widehat{\mathcal T}(P^*)\succeq\delta_v I.
\]
At this solution the following explicit coupling bound holds:
\begin{equation}\label{eq:original-coupling}
\begin{aligned}
q_*:=\sup_{t\in[0,T]}\max\big\{&
\|\mathcal T^{-1}H^\top \mathcal S^{-1}H\|_2,\\
&\|\widehat{\mathcal T}^{-1}\widehat H^\top
       \widehat{\mathcal S}^{-1}\widehat H\|_2\big\}<1.
\end{aligned}
\end{equation}
All blocks here are evaluated at $P^*(t)$.
\end{assumption}
Condition~\eqref{eq:original-coupling} bounds the coupling between the
control and disturbance in the diffusion term and ensures local
contractivity of the direct gain update. 

\begin{theorem}[Outer-loop convergence]
\label{thm:outer-monotone}
Under Assumption~\ref{ass:outer-regular}, there is a neighborhood of
$F^*,\widetilde F^*$ in which the successive outer loop,
with the inner problem solved exactly at each step, has the following properties.

\noindent(1) Every fixed-disturbance inner problem is solvable and
all updates are well defined. All gains are bounded and continuous,
and generate states in $S^2_{\mathbb F}$.

\noindent(2) There are $\lambda>0$, $q\in(0,1)$ and $\rho>0$ such
that, if
\[
\begin{aligned}
\|X\|_\lambda&=\sup_{0\le t\le T}e^{-\lambda(T-t)}\|X(t)\|_F,\\
d_k&=\max\{\|F^k-F^*\|_\lambda,
                  \|\widetilde F^k-\widetilde F^*\|_\lambda\},
\end{aligned}
\]
and $d_0\le\rho$, then $d_k\le q^kd_0$.
No monotone ordering of the outer value matrices is asserted.

\noindent(3) As $k\to\infty$, the following limits hold:
\begin{equation}\label{eq:outer-convergence}
\begin{aligned}
\lim_{k\to\infty}
\|P^{k+1}-P^*\|_{\infty}
&=0,\quad
\lim_{k\to\infty}
\|Q^{k+1}-Q^*\|_{\infty}
&=0,\\
\lim_{k\to\infty}
\|F^{k+1}-F^*\|_{\infty}
&=0,\quad
\lim_{k\to\infty}
\|\widetilde F^{k+1}-\widetilde F^*\|_{\infty}
&=0,\\
\lim_{k\to\infty}
\|L^{k+1,*}-L^*\|_{\infty}
&=0,\quad
\lim_{k\to\infty}
\|\widetilde L^{k+1,*}-\widetilde L^*\|_{\infty}
&=0.
\end{aligned}
\end{equation}
\end{theorem}
\begin{proof}
(1) The fixed-disturbance terminal Riccati equations at
$F^*,\widetilde F^*$ have solution $P^*,Q^*$ with uniformly positive definite matrices in the control
updates. By terminal-ODE continuous dependence there is a
supremum-norm neighborhood of these disturbance gains in which
solutions exist throughout $[0,T]$ and all four matrices in the gain
updates remain uniformly positive definite. This can be proved by extending the smooth vector
field from a compact neighborhood of the reference solution and using
Gronwall's inequality to keep solutions in that neighborhood. Theorem~\ref{thm:inner-convergence} applies to each such
problem. The update formulas are bounded and continuous there.

(2) Substitute the inner optimal control formula into the successive disturbance formula. It gives, at $P^{k+1},Q^{k+1}$,
\begin{equation}\label{eq:original-expanded}
\begin{aligned}
F^{k+1}={}&\mathcal T^{-1}(g_1-H^\top \mathcal S^{-1}g_2)
              -\mathcal T^{-1}H^\top \mathcal S^{-1}HF^k,\\
\widetilde F^{k+1}={}&\widehat{\mathcal T}^{-1}
 (\widehat g_1-\widehat H^\top\widehat{\mathcal S}^{-1}\widehat g_2)-\widehat{\mathcal T}^{-1}\widehat H^\top\widehat{\mathcal S}^{-1}
                  \widehat H\widetilde F^k.
\end{aligned}
\end{equation}
Choose $q_0$ strictly between $q_*$ and $1$. By continuity, shrink
the neighborhood so the norms of the two direct coefficients
in \eqref{eq:original-expanded} are at most $q_0$.
For two disturbance pairs in this neighborhood, let $E(t)$ be the
maximum norm of the differences of their two inner optimal value
matrices, and let $D(t)$ be that of the disturbance differences.
Local Lipschitz bounds for the Riccati terminal equations give
\[
E(t)\le b\int_t^T e^{a(s-t)}D(s)\,ds
\]
for finite $a,b$. In \eqref{eq:original-expanded}, separate the
direct gain difference at fixed value matrices from the value
matrix difference at fixed gains. The former has bound $q_0D(t)$;
the latter has bound $cE(t)$ for a finite $c$, because all value
matrices and gains remain in a bounded neighborhood where the
matrices in the gain updates are uniformly positive definite. Therefore the
maximum weighted norm of the output gain differences is at most
\[
\left(q_0+\frac{cb}{\lambda-a}\right)\|D\|_\lambda,
\qquad \lambda>a.
\]
Choose $\lambda>a+cb/(1-q_0)$ and denote the factor by $q<1$.
The joint equations \eqref{form} show that $F^*,\widetilde F^*$
are a fixed point of the original update. Choose $\rho$ small enough
that its weighted ball lies in the preceding neighborhood,
using $\|X\|_\infty\le e^{\lambda T}\|X\|_\lambda$.
The error estimate gives $d_{k+1}\le qd_k$, proving that this ball
is preserved and that $d_k\le q^kd_0$. Neighborhood preservation is
a conclusion here, not a separate global invariant-set assumption.

(3) The weighted norm is equivalent to the uniform norm on $[0,T]$.
Continuous dependence of the inner terminal equations gives value
matrix convergence; the minimizing gain formulas give controller
gain convergence. This proves (3).
\end{proof}

The proof is local and conditional on~\eqref{eq:original-coupling}.
Zero disturbance initialization need not lie in its attraction
neighborhood, and no monotone ordering of outer values is asserted.

\begin{corollary}[Exact off-policy convergence]
\label{cor:exact-data-convergence}
Suppose that Assumption~\ref{ass:outer-regular} holds and that the
initial disturbance gains $F^0,\widetilde F^0$ satisfy $d_0\leq\rho$,
where $d_0$ and $\rho$ are as in Theorem~\ref{thm:outer-monotone}.
Suppose further that conditions (i)--(iii) of
Proposition~\ref{prop:data-recovery} hold at every policy evaluation.
Then the data-based policy iteration, with the inner problem solved
exactly at each outer iteration, converges as stated in
Theorems~\ref{thm:inner-convergence} and~\ref{thm:outer-monotone}.
\end{corollary}
\begin{proof}
For identical initial gains, Proposition~\ref{prop:data-recovery}
ensures that each data-based policy evaluation recovers exactly the
value matrices and auxiliary matrices of the model-based iteration.
Since both iterations use the same control improvement formulas,
induction on $j$ shows that their inner-loop iterates coincide.
By Theorem~\ref{thm:inner-convergence}, they converge to the same
inner-loop limits. Consequently, the disturbance gain updates coincide
at each outer iteration. Induction on $k$ then establishes the
equivalence of the two outer-loop sequences. The outer-loop convergence
follows from Theorem~\ref{thm:outer-monotone}.
\end{proof}
The limiting controller $\kappa^*=(L^*,\widetilde L^*)$ satisfies
Lemma~\ref{lem:feedback-verification}.
Moreover, finite-horizon mean-square estimates imply continuity of
$\kappa\mapsto\mathcal L_\kappa$ in operator norm under uniform
convergence of bounded feedback gains. Since
$\|\mathcal L_{\kappa^*}\|_{[0,T]}<\gamma$, the convergent control gains
also achieve disturbance attenuation level $\gamma$ for all sufficiently
large outer iterations.
 
\subsection{Error Analysis}
The equivalence result above assumes exact representation and exact
data. In numerical implementation, errors arise from basis-function
approximation, sample estimates of expectations, numerical integration,
and termination of the inner iteration. We first estimate the error in
the least-squares solution.

\begin{lemma}[Error bound for least-squares estimation]\label{lem:regression-error}
Let the data equation without observation errors for a coefficient vector $\zeta$ be
\[
\Theta=\Phi\zeta+r_{\rm rep},\qquad
\sigma_{\min}(\Phi)\geq\sigma_0>0.
\]
Here $r_{\rm rep}$ is the residual due to the basis approximation,
and $\sigma_{\min}$ denotes the smallest singular value. Suppose the observed matrices are $\Phi_{\rm est}=\Phi+\Delta\Phi$, $\Theta_{\rm est}=\Theta+\Delta\Theta$, where $\|\Delta\Phi\|_2\leq\sigma_0/2$. Then the least-squares estimate satisfies
\begin{equation}\label{eq:regression-error-bound}
\|\zeta_{\rm est}-\zeta\|_2
\leq\frac{2}{\sigma_0}
 \bigl(\|r_{\rm rep}\|_2+\|\Delta\Theta\|_2
       +\|\Delta\Phi\|_2\|\zeta\|_2\bigr).
\end{equation}
\end{lemma}
\begin{proof}
For every unit vector $z$,
\[
\|\Phi_{\rm est} z\|_2\geq\|\Phi z\|_2-\|\Delta\Phi\|_2
\geq\sigma_0/2.
\]
Thus $\Phi_{\rm est}$ has full column rank and $\|\Phi_{\rm est}^\dagger\|_2\leq2/\sigma_0$. Since $\Phi_{\rm est}^\dagger\Phi_{\rm est}=I$,
\[
\zeta_{\rm est}-\zeta
 =\Phi_{\rm est}^\dagger
   (r_{\rm rep}+\Delta\Theta-\Delta\Phi\zeta).
\]
Taking norms and applying the triangle inequality together with the bound $\|\Phi_{\rm est}^{\dagger}\|_2\leq 2/\sigma_0$ yield \eqref{eq:regression-error-bound}.
\end{proof}

On a bounded set where the matrices in the gain updates are uniformly positive
definite, the policy-improvement formulas are Lipschitz continuous in
the estimated matrix functions. For an approximation $\mathcal S_{\rm app}$ of $\mathcal S$,
\[
\mathcal S_{\rm app}^{-1}-\mathcal S^{-1}
=\mathcal S_{\rm app}^{-1}(\mathcal S-\mathcal S_{\rm app})\mathcal S^{-1}.
\]
Thus $\mathcal S\succeq\delta I$, $\delta>0$, and
$\|\mathcal S_{\rm app}-\mathcal S\|_2\leq\delta/2$ imply
$\|\mathcal S_{\rm app}^{-1}-\mathcal S^{-1}\|_2
\leq2\delta^{-2}\|\mathcal S_{\rm app}-\mathcal S\|_2$.
The other inverse blocks obey the same estimate. The reconstruction
map in~\eqref{eq:basis-expansion} is bounded because the basis
functions are continuous on $[0,T]$. Thus~\eqref{eq:regression-error-bound}
gives a uniform error estimate for the reconstructed approximation.

This comparison does not yet bound the error relative to the true
evaluation functions. Let $\mathcal Z_{{\rm ex},k}$ denote the collection in~\eqref{eq:block-order}
obtained by exact evaluation of the final inner policies. Let
$\mathcal Z_{\zeta_k}$ contain the corresponding basis approximations
in~\eqref{eq:basis-expansion}. For these collections, use the maximum
of the component uniform norms. Define
\begin{equation}\label{eq:function-approximation-error}
\varepsilon_{{\rm app},k}
 =\|\mathcal Z_{\zeta_k}-\mathcal Z_{{\rm ex},k}\|_\infty.
\end{equation}
By the triangle inequality, its estimation error is bounded by the sum
of $\varepsilon_{{\rm app},k}$ and the coefficient error multiplied
by the norm of the basis expansion map. A small regression residual
$r_{{\rm rep},k}$ does not imply a small approximation error
$\varepsilon_{{\rm app},k}$, since finitely many data equations do
not determine functions outside the approximation space.

\subsection{Inner-Loop Errors}
Fix $k$ and keep $F^k,\widetilde F^k$ fixed. Let
$L_{\rm est}^{k+1,j},\widetilde L_{\rm est}^{k+1,j}$ denote the control
gains returned by the approximate algorithm. In particular,
$P^{k+1,j+1},Q^{k+1,j+1}$ in this subsection are the exact evaluations
of $L_{\rm est}^{k+1,j},\widetilde L_{\rm est}^{k+1,j}$.
Define the controller error directly in the algorithm notation:
\[
r^{k+1,j}=\max\{\|L_{\rm est}^{k+1,j}-L^{k+1,*}\|_\infty,
\|\widetilde L_{\rm est}^{k+1,j}-\widetilde L^{k+1,*}\|_\infty\}.
\]
For that same controller let $\epsilon^{k+1,j}$ bound the maximum
uniform error in its estimated $P,Q$ and the auxiliary blocks in~\eqref{offpolicy-auxiliaries}.
The comparison is with evaluation of the actual current controller,
not with evaluation of a controller from a separate exact iteration. The preceding
regression lemma and the basis expansion bound imply
\[
\epsilon^{k+1,j}\le\varepsilon_{{\rm app},k,j}
                      +C_{\rm bas}\delta_{{\rm reg},k,j},
\]
where $\varepsilon_{{\rm app},k,j}$ is the approximation error
in~\eqref{eq:function-approximation-error} for evaluation $(k,j)$,
$\delta_{{\rm reg},k,j}$ is the coefficient error bound
in~\eqref{eq:regression-error-bound}, and
\[
C_{\rm bas}:=\max_{t\in[0,T]}
 \left(\sum_{r=1}^R|\psi_r(t)|^2\right)^{1/2}
\]
bounds the reconstruction map from the coefficient Euclidean norm
to the maximum uniform norm of the component matrices.

\begin{lemma}[Quadratic inner evaluation error]\label{lem:inner-quadratic}
For controller gains in a sufficiently small bounded neighborhood of
$L^{k+1,*},\widetilde L^{k+1,*}$, there is $C_E<\infty$ such that
\begin{equation}\label{eq:inner-quadratic}
\begin{aligned}
\|P^{k+1,j+1}-P^{k+1,*}\|_\infty
 &\le C_E(r^{k+1,j})^2,\\
\|Q^{k+1,j+1}-Q^{k+1,*}\|_\infty
 &\le C_E(r^{k+1,j})^2.
\end{aligned}
\end{equation}
The raw blocks in~\eqref{offpolicy-auxiliaries} and the control
numerators $g_2+HF^k$, $\widehat g_2+\widehat H\widetilde F^k$
satisfy the same quadratic bound. The disturbance gain numerators
$g_1(P^L)+H(P^L)^\top L$ and
$\widehat g_1(P^L,Q^L)+\widehat H(P^L)^\top\widetilde L$
contain the first-order terms
\[
\begin{aligned}
&H(P^{k+1,*})^\top(L-L^{k+1,*}),\\
&\widehat H(P^{k+1,*})^\top
(\widetilde L-\widetilde L^{k+1,*}),
\end{aligned}
\]
respectively.
\end{lemma}
\begin{proof}
Apply \eqref{eq:lower-bound-comparison} to
$L=L_{\rm est}^{k+1,j}$ and
$\widetilde L=\widetilde L_{\rm est}^{k+1,j}$. Its forcing consists
of squared controller differences from the inner optimal gains.
The finite-horizon fundamental matrices have uniformly bounded
second moments on a bounded controller neighborhood, by Gronwall's
inequality. The representation in \eqref{eq:lyapunov-representation}
therefore bounds the centered value difference by
$C(r^{k+1,j})^2$. The mean equation has this difference as an
additional forcing, and gives the same bound. Each auxiliary block
in \eqref{offpolicy-auxiliaries} is a bounded linear function of
$P,Q$, which proves its bound as well.
For the disturbance numerator, writing $P_*=P^{k+1,*}$ and
$L_*=L^{k+1,*}$ gives the exact difference
\[
\begin{aligned}
 &g_1(P^L)-g_1(P_*)+[H(P^L)-H(P_*)]^\top L\\
 &\qquad+H(P_*)^\top(L-L_*).
\end{aligned}
\]
The first two terms are quadratic in $r^{k+1,j}$ by the
evaluation bound and local boundedness of $L$. Applying the same
decomposition to $\widehat g_1(P,Q)+\widehat H(P)^\top\widetilde L$
gives the mean-branch statement.
\end{proof}

\begin{theorem}[Inner-loop robustness]\label{thm:inner-robustness}
For each fixed $k$ satisfying Assumption~\ref{ass:inner}, there are
$\rho,\epsilon_*>0$ and $C_0,C_1,C_2<\infty$ such that
$q_{\rm in}=C_0\rho<1$ and the following holds. If
\[
\begin{aligned}
r^{k+1,0}&\le\rho,\\
\sup_j\epsilon^{k+1,j}&\le
\min\{\epsilon_*,(1-q_{\rm in})\rho/C_1\},
\end{aligned}
\]
then all approximate control updates are well defined, the matrices inverted in their control
updates remain uniformly positive definite, and their bounded gains
generate states in $S^2_{\mathbb F}$. Moreover,
\begin{equation}\label{eq:inner-iss}
\begin{aligned}
r^{k+1,j+1}&\le C_0(r^{k+1,j})^2+C_1\epsilon^{k+1,j}\\
 &\le q_{\rm in}r^{k+1,j}+C_1\epsilon^{k+1,j},\\
r^{k+1,j}&\le q_{\rm in}^{j}r^{k+1,0}
 +C_1\sum_{i=0}^{j-1}q_{\rm in}^{j-1-i}\epsilon^{k+1,i}.
\end{aligned}
\end{equation}
The maximum of the two estimated value errors at evaluation $j+1$
is at most $C_2(r^{k+1,j})^2+\epsilon^{k+1,j}$.
Vanishing evaluation errors imply convergence to
$P^{k+1,*},Q^{k+1,*},L^{k+1,*},\widetilde L^{k+1,*}$.
Uniformly bounded errors give
\[
\limsup_j r^{k+1,j}\le
\frac{C_1\sup_j\epsilon^{k+1,j}}{1-q_{\rm in}}.
\]
For any prescribed bounded continuous initial controller, sufficiently
small uniformly bounded errors keep a finite initial segment close
to the exact iteration and bring it into the above neighborhood.
The displayed estimates then apply with the index shifted.
\end{theorem}
\begin{proof}
The control update \eqref{data-control-improvement} is Lipschitz in
its estimated blocks on a bounded neighborhood where the matrices inverted in the control
updates have a common positive lower bound. This follows from
$A^{-1}-B^{-1}=A^{-1}(B-A)B^{-1}$. Write its Lipschitz constant as
$C_I$. Lemma~\ref{lem:inner-quadratic} bounds the difference between
exact evaluation at the current approximate controller and evaluation
at the inner optimal controller by $C_E(r^{k+1,j})^2$.
Add the current evaluation error. Applying the Lipschitz control
formula gives the first inequality in \eqref{eq:inner-iss}, with
$C_0=C_IC_E$ and $C_1=C_I$.

Choose $\rho$ small enough that $C_0\rho<1$ and the exact evaluated
matrices inverted in the control updates in this neighborhood are bounded below by
$(3\delta_u/4)I$. Choose $\epsilon_*$ so their perturbations have norm
at most $\delta_u/4$. The estimated matrices in the control updates are then bounded below by
$(\delta_u/2)I$. The error threshold implies by induction that
$r^{k+1,j}\le\rho$ at every step. This proves all updates exist;
bounded gains give the finite-horizon state estimate. Iterating the
linear inequality gives the convolution bound. Add the evaluation
error to Lemma~\ref{lem:inner-quadratic} for the estimated value
bound. A finite-prefix and vanishing-tail split of the convolution
proves convergence when errors vanish; the geometric sum proves
the bounded-error assertion.

For a prescribed initial controller outside this neighborhood,
Theorem~\ref{thm:inner-convergence} places some finite exact iterate
inside the ball of radius $\rho/2$. The finitely many preceding
linear evaluation equations depend continuously on their gains,
and the matrices inverted at each control improvement are uniformly positive definite.
Finite induction supplies a positive uniform error threshold keeping
the approximate segment close to this exact segment and placing its
last controller inside the radius-$\rho$ ball. Reduce that threshold
to the local threshold above and apply the proved estimates.
This gives existence of a threshold, not a numerical threshold
independent of the problem and initialization.
\end{proof}

Constants in this subsection are for fixed $k$; uniform use along
the outer iteration requires common regularity, reconstruction, and
data-conditioning bounds. Estimated symmetric blocks are reconstructed
in symmetric coordinates and checked for the required positive definiteness conditions.

\subsection{Outer-Loop Errors}
If the inner loop stops at $j=J$, evaluate its final controller once
more, as in Algorithm~\ref{alg}. Let $\epsilon_{{\rm fin},k}$ bound
the error of this final evaluation. Compute the exact disturbance
update from the inner optimal values $P^{k+1,*},Q^{k+1,*}$ using
\eqref{PI-disturbance}. The difference between the approximate
returned update and this exact update, in each of the two gains,
is bounded by
\begin{equation}\label{eq:inner-outer-bridge}
\eta_k=C_B\big(r^{k+1,J}+C_E(r^{k+1,J})^2+\epsilon_{{\rm fin},k}\big).
\end{equation}
Indeed the final exact evaluation differs from the optimal inner
evaluation by Lemma~\ref{lem:inner-quadratic}; the inverse identity
makes the original successive update Lipschitz on a bounded
neighborhood where the matrices in the gain updates are uniformly
positive definite. Its direct use of
the returned controller gain contributes the first-order term
$r^{k+1,J}$, which cannot be omitted when the mixed blocks are nonzero. Equation~\eqref{eq:inner-iss}
accounts for all earlier inner errors. A small difference between
successive gains alone does not bound $r^{k+1,J}$.

\begin{theorem}[Local outer-loop robustness]\label{thm:inexact}
Under Assumption~\ref{ass:outer-regular}, sufficiently near the final
gains $F^*,\widetilde F^*$, there are $\lambda>0$, $q\in(0,1)$
and $\rho_o>0$ with the following property. Let
$F_{\rm est}^k,\widetilde F_{\rm est}^k$ denote the approximate
disturbance gains. Define
\[
\begin{aligned}
\|X\|_\lambda&=\sup_{0\le t\le T}e^{-\lambda(T-t)}\|X(t)\|_F,\\
d_k&=\max\{\|F_{\rm est}^k-F^*\|_\lambda,
\|\widetilde F_{\rm est}^k-\widetilde F^*\|_\lambda\}.
\end{aligned}
\]
If $d_0\le\rho_o$ and the disturbance gain update errors bounded by
\eqref{eq:inner-outer-bridge} satisfy
$\sup_k\eta_k\le(1-q)\rho_o$, then the outer iteration stays in
this neighborhood and
\begin{equation}\label{eq:inexact-rate}
d_k\le q^kd_0+\sum_{i=0}^{k-1}q^{k-1-i}\eta_i.
\end{equation}
If $\eta_k\to0$, both disturbance gains converge uniformly to
the Riccati gains $F^*,\widetilde F^*$. If $\eta_k\le\bar\eta$, then
\begin{equation}\label{eq:error-floor}
\limsup_{k\to\infty}\max\{\|F_{\rm est}^k-F^*\|_\infty,
\|\widetilde F_{\rm est}^k-\widetilde F^*\|_\infty\}
\le e^{\lambda T}\bar\eta/(1-q).
\end{equation}
The conclusion also applies after a finite initial segment entering
the neighborhood, with the index shifted.
\end{theorem}
\begin{proof}
Continuous dependence of the fixed-disturbance terminal equations
provides a supremum-norm neighborhood of $F^*,\widetilde F^*$
where their inner solutions exist on $[0,T]$, remain close to
$P^*,Q^*$, and all matrices in the gain updates are uniformly positive definite.
This follows by extending the smooth right-hand side from a compact
neighborhood of the reference solution and using Gronwall's inequality
to keep its solution in that neighborhood.
For any two disturbance gain pairs in this neighborhood, let
$E(t)$ be the maximum norm of the differences of their inner optimal
value matrices, and $D(t)$ that of their disturbance gains.
The terminal integral equations and local Lipschitz bounds give
\[
E(t)\le b\int_t^T e^{a(s-t)}D(s)\,ds.
\]
The original update expands as in \eqref{eq:original-expanded}.
Choose $q_0\in(q_*,1)$. By reducing the neighborhood,
its direct gain-difference coefficient has norm at most $q_0$; its remaining value-difference terms
have a finite Lipschitz constant $c$. Its output differences are
therefore bounded in weighted norm by
$(q_0+cb/(\lambda-a))\|D\|_\lambda$. Choose
$\lambda>a+cb/(1-q_0)$ and let $q<1$ dominate this factor.
Choose $\rho_o$ so that its weighted ball is contained in the
preceding supremum-norm neighborhood, using
$\|X\|_\infty\le e^{\lambda T}\|X\|_\lambda$.
Comparison with the fixed gains $F^*,\widetilde F^*$ gives
$d_{k+1}\le qd_k+\eta_k$. The stipulated error threshold proves
neighborhood preservation by induction. Iterating proves
\eqref{eq:inexact-rate}; the geometric sum proves
\eqref{eq:error-floor}. The vanishing-error claim follows by splitting
the sum into a finite prefix and a vanishing tail. Finally, continuity
along a finite prefix of the exact convergent outer iteration ensures
entry for sufficiently small errors on that prefix.
\end{proof}

This local perturbation estimate does not assert monotonicity under
errors. It is conditional on the disturbance gain update error bound
\eqref{eq:inner-outer-bridge}; a small change in successive values or
a small regression residual alone does not certify that bound.
We now consider the case where the inner loop performs exactly $J_k$
iterations at the $k$th outer iteration. Under the preceding uniform
bounds, if $r^{k+1,0}\le R_k\le\rho$ and $\epsilon^{k+1,j}\le\bar\epsilon_k$
for $0\le j<J_k$, then \eqref{eq:inner-iss} yields
\[
r^{k+1,J_k}\le q_{\rm in}^{J_k}R_k+
 \frac{C_1\bar\epsilon_k(1-q_{\rm in}^{J_k})}{1-q_{\rm in}}.
\]
Together with a final evaluation error bound, this yields a bound on the disturbance update error $\eta_k$.
The convergence conclusion requires this error bound, in addition to
the stopping conditions in Algorithm~\ref{alg}.

\begin{corollary}[Inner budget and gain error]
\label{cor:budget}
Assume the local hypotheses of Theorem~\ref{thm:inexact} and
common constants for the inner estimates. Suppose that, for each $k$,
the inner loop performs exactly $J_k$ iterations, $r^{k+1,0}\le R_k\le\rho$,
and the inner evaluation errors satisfy the threshold in
Theorem~\ref{thm:inner-robustness}.
Let $\bar\epsilon_k$ and $\epsilon_{{\rm fin},k}$ bound the
inner and final evaluation errors, respectively. Define
\[
\begin{aligned}
 b_k&=q_{\rm in}^{J_k}R_k+
       \frac{C_1\bar\epsilon_k}{1-q_{\rm in}},\\
 h_k&=C_B(b_k+C_E b_k^2+\epsilon_{{\rm fin},k}).
\end{aligned}
\]
If $h_k\le(1-q)\rho_o$ for every $k$, \eqref{eq:inexact-rate}
holds with $h_k$ in place of $\eta_k$. There is a common
constant $C_L$ such that the returned controller obeys
\[
 \|\kappa_{{\rm ret},k}-\kappa^*\|_\infty
 \le b_k+C_Le^{\lambda T}d_k ,
\]
where the norm of a controller pair is the maximum of the two
uniform gain norms. In particular, if $b_k$ and
$\epsilon_{{\rm fin},k}$ tend to zero, the returned control
gains converge uniformly to $\kappa^*$. This condition holds,
for example, if $J_k\to\infty$ and the two evaluation error
bounds tend to zero, subject to the stated neighborhood and
error thresholds.
\end{corollary}
\begin{proof}
Equation~\eqref{eq:inner-iss} gives $r^{k+1,J_k}\le b_k$, and
\eqref{eq:inner-outer-bridge} bounds the disturbance update
error by $h_k$. On the common local neighborhood, terminal-ODE
continuous dependence bounds the differences in the inner optimal
values by a constant times the uniform difference in disturbance
gains. The two minimizing feedback formulas are locally Lipschitz
in those values and in the disturbance gains, by the uniform
inverse bounds. Their errors relative to $\kappa^*$ are therefore
bounded by $C_Le^{\lambda T}d_k$. The triangle inequality gives
the controller estimate. The final assertion follows from
Theorem~\ref{thm:inexact}.
\end{proof}

\begin{lemma}[Transfer of the strict attenuation margin]
\label{lem:attenuation-transfer}
For feedback gains in a bounded set there is a constant
$C_{\rm op}<\infty$ such that
\[
 \|\mathcal L_{\kappa}-\mathcal L_{\kappa^*}\|_{[0,T]}
 \le C_{\rm op}\|\kappa-\kappa^*\|_\infty .
\]
Consequently a sufficient condition for a returned controller to
satisfy Definition~\ref{def} is
\[
 C_{\rm op}(b_k+C_Le^{\lambda T}d_k)
 <\gamma-\|\mathcal L_{\kappa^*}\|_{[0,T]} ,
\]
under the hypotheses of Corollary~\ref{cor:budget}.
\end{lemma}
\begin{proof}
At zero initial state, the state driven by any $v$ under the
reference feedback has $L^2$ norm bounded by a uniform constant
times $\|v\|_{L^2}$. Under the same disturbance, subtract the
two closed-loop equations. The state difference has bounded linear
coefficients and drift and diffusion forcing from the gain
difference applied to the reference state and its mean.
The finite-horizon state estimate and the contraction
$\|\mathbb Ex\|_{L^2}\le\|x\|_{L^2}$ give an $L^2$ bound on
the state difference proportional to
$\|\kappa-\kappa^*\|_\infty\|v\|_{L^2}$. The difference of the
feedback inputs obeys the same bound, by adding and subtracting
the current feedback applied to the reference state. Bounded
output weights give the operator estimate by taking the supremum
over $v$. The triangle inequality then gives the strict margin.
\end{proof}

\section{Numerical simulation}
We consider a scalar example with $T=\gamma=M=N=1$,
$A=\bar A=C=\bar C=0$, and
\[
\begin{aligned}
B_1=B_2=D_1=D_2&=\tfrac14,\\
\bar B_1=\bar B_2=\tfrac18,&\qquad\bar D_1=\bar D_2=\tfrac14.
\end{aligned}
\]
The solution of~\eqref{re} is, with $p(t)=1-t$,
\begin{equation}\label{eq:benchmark-solution}
\begin{aligned}
P^*=Q^*&=p,\qquad L^*=-F^*=-p/4,\\
\widetilde L^*&=-\widetilde F^*=-3p/8.
\end{aligned}
\end{equation}
Indeed, the equilibrium input terms cancel and the Riccati equations reduce to
$\dot p+1=0$. The control denominators are at least $1$;
the centered and mean disturbance denominators are at least $15/16$
and $3/4$. The mixed blocks are $H=p/16$ and $\widehat H=p/4$,
and~\eqref{eq:original-coupling} holds with $q_*=1/15$.

For data collection, 48 independent populations use inputs
$u=\mu_u+a_u\eta$, $v=\mu_v+a_v\eta$, where $\eta$ is a standard
normal initial variable independent of $W$. The four exploration
signals are linear combinations of $1$, $\sin(2\pi t)$,
$\cos(2\pi t)$, $\sin(4\pi t)$, and $\cos(4\pi t)$ with independent
$\mathcal N(0,0.7^2)$ coefficients. Each population starts from
$x_0=m_0+s_0\eta$, with $m_0\sim \mathcal N(0,0.7^2)$ and
$s_0=|\mathcal N(0,0.7^2)|+0.1$.
We use 256 time intervals, one regression window per eight intervals,
and the basis $\psi_r(t)=(1-t)t^{r-1}$, $r=1,\ldots,4$.
The moments are obtained either from their deterministic equations
or from 512 and 2048 Euler paths per population; the same empirical
population mean is used throughout each finite-path experiment.
The integrals are approximated by the trapezoidal rule.

Initialize $L^{1,0}=\widetilde L^{1,0}=0$,
$F^0=F^*+0.015(1-t)$, and
$\widetilde F^0=\widetilde F^*-0.01(1-t)$.
At each outer step, the inner loop uses tolerance $10^{-10}$ for
gain changes and a maximum of 12 improvements, followed by a final
evaluation of the returned controller. The exact model iteration
with fourth-order Runge--Kutta evaluation gives a maximum error of
$5.12\times10^{-14}$ in the four gains after ten outer steps.
The largest observed increase of an inner value is
$5.6\times10^{-17}$, at roundoff level.

\begin{table}[t]
\caption{Errors after eight outer iterations}
\label{tab:revision-data}
\centering\small\setlength{\tabcolsep}{3pt}
\begin{tabular}{lrrr}
\hline
Evaluation & $e_P$ & $e_Q$ & $e_G$\\
\hline
Population moments & $3.22\,10^{-5}$ & $3.58\,10^{-5}$ & $5.79\,10^{-5}$\\
512 paths/population & $8.20\,10^{-2}$ & $3.96\,10^{-2}$ & $7.50\,10^{-2}$\\
2048 paths/population & $1.79\,10^{-2}$ & $8.47\,10^{-3}$ & $6.28\,10^{-2}$\\
\hline
\end{tabular}
\end{table}

Table~\ref{tab:revision-data} reports errors relative to the analytic
solution in~\eqref{eq:benchmark-solution}. The quantities $e_P$ and $e_Q$
denote the maximum absolute errors in $P$ and $Q$, respectively, over
the time grid. The quantity $e_G$ denotes the maximum absolute error
over all four feedback gains and all grid points.

All $1536\times48$ data designs have rank 48. Across all evaluations,
the smallest singular values after scaling columns to unit norm
are 0.02588, 0.02585, and 0.02575 for the moment, 512-path,
and 2048-path runs. The corresponding minimum values among the four
denominators on the grid are 0.7443, 0.7458, and 0.7580.
As a separate exact-representation check, polynomial exploration
with analytic population moments and exact Gauss quadrature gives
a maximum row residual of $1.11\times10^{-15}$ and coefficient
recovery error of $3.36\times10^{-14}$. Additional numerical results
for mean-field coupling and unequal input dimensions are presented
in Section~VI-A.

These results distinguish the exact model iteration from approximate
data evaluation. The finite-path errors remain appreciable, and the
moment-data iteration has a quadrature and representation error floor.
The runs illustrate local convergence and do not certify the attraction
radius or a statistical sampling rate. Numerical positivity and error
checks are on the grid; the reference lower bounds above hold analytically
throughout $[0,1]$.

\subsection{Additional checks with mean coupling and unequal dimensions}

\emph{Coupled scalar reference.}
Take $T=1/4$, $M=N=\gamma=1$, $A=\bar A=C=0$,
$\bar C=1/2$, and for $i=1,2$ set
$B_i=1$, $\bar B_i=1/2$, $D_i=\bar D_i=1/4$.
Writing $\tau=T-t$, the reference gains and values are
\[
\begin{aligned}
 P^*&=\tau, & Q^*&=\tau+\tau^2/8,\\
 F^*&=P^*, & \widetilde F^*&=3Q^*/2+P^*/4,\\
 L^*&=-F^*, & \widetilde L^*&=-\widetilde F^*.
\end{aligned}
\]
In each branch the control and disturbance have identical
input coefficients. The opposite reference gains cancel their
joint drift, diffusion and signed input cost. The two evaluation
equations therefore reduce to
$\dot P^*+1=0$ and $\dot Q^*+1+P^*/4=0$.
The formulas also solve the two stationarity equations in
the proof of Lemma~\ref{lem:feedback-verification}.
The control denominators are at least $1$, and the disturbance
denominators are at least $63/64$ and $15/16$, respectively.
In~\eqref{eq:original-coupling}, the two ratios are
$h^2/(1-h^2)$ for $h=P^*/16$ and $h=P^*/4$,
so $q_*=1/255$. These bounds apply on the entire interval.

Starting with $F^0=\widetilde F^0=0$, we integrate the fixed-disturbance
Riccati equations by RK4 and apply the successive disturbance update
for eight outer iterations. The integration uses grid spacings
$T/256$ and $T/512$, with linear interpolation of the current
disturbance gains at RK midpoints. On both grids, the maximum value
and gain errors relative to the displayed solution are below $10^{-12}$.
This is a model-based check of the two branches and documents the
observed behavior from zero disturbance gains for this example.

\emph{Unequal-dimension exact policy evaluation.}
Set $T=\gamma=1$, $(n,n_u,n_v)=(2,1,2)$, $M=I_2$, $N=(1,0)^\top$,
and $A=\bar A=C=\bar C=0$. Define the input matrices by
\[
\begin{aligned}
 B_2&=\tfrac14(1,2)^\top,\quad
 D_2=\tfrac18(1,2)^\top,\\
 B_1&=\tfrac14\begin{pmatrix}2&-1\\1&2\end{pmatrix},\quad
 D_1=\tfrac18\begin{pmatrix}1&2\\-2&1\end{pmatrix},\\
 \widehat B_2&=\tfrac32 B_2,\quad
 \widehat B_1=\tfrac54 B_1,\quad
 \widehat D_2=2D_2,\quad \widehat D_1=\tfrac32 D_1.
\end{aligned}
\]
For the zero target gains, $P=Q=(1-t)I_2$, all auxiliary
blocks have the single basis function $1-t$, and
$\widehat H=3H\ne H$ for $t<1$.
For each experiment, take an independent symmetric sign $\xi$
as initial randomness and use
\[
 x(0)=m_0+y_0\xi,\qquad
 u=\bar u+a\xi,\qquad v=\bar v+b\xi .
\]
The constant design vectors $(m_0,y_0,a,b,\bar u,\bar v)$ are
generated by 64 independent standard Gaussian draws in ten
dimensions using NumPy's seeded generator (seed 1217).
For $d_c=B_2a+B_1b$, $d_m=\widehat B_2\bar u+\widehat B_1\bar v$,
$\sigma_c=D_2a+D_1b$, and
$\sigma_m=\widehat D_2\bar u+\widehat D_1\bar v$, the exact moments are
\[
\begin{aligned}
 m(t)&=m_0+td_m,\quad z_c(t)=\mathbb E[y(t)\xi]=y_0+td_c,\\
 \mathbb E[y(t)y(t)^\top]
 &=z_c(t)z_c(t)^\top+t(\sigma_c\sigma_c^\top+\sigma_m\sigma_m^\top).
\end{aligned}
\]
We use eight equal windows per design with three-point Gauss
quadrature, exact for the polynomial integrands in this check.
The $512\times30$ design has rank 30 and column-normalized
smallest singular value $0.2964$. Substituting the model coefficients
into each row gives a maximum absolute residual below $2\times10^{-15}$,
and the recovered coefficients have maximum absolute error below
$10^{-14}$ after undoing column scaling. Repeating the design with
$m_0=\bar u=\bar v=0$ gives rank 15, with the mean columns zero.

For Table~\ref{tab:revision-data}, the prescribed initialization
uses the analytic reference gains. Its errors are measured after
eight outer updates on the time grid. The grid margins reported
for the update matrices concern those inversions. A strict
attenuation guarantee for a finite-run controller requires a
separate bound, such as Lemma~\ref{lem:attenuation-transfer}.

\section{Conclusion}
This paper proposed a model-free off-policy reinforcement learning
algorithm for the finite-horizon stochastic $H_\infty$ control of linear
mean-field systems with state-, control-, and disturbance-dependent
diffusion. Based on an integral policy evaluation identity, the proposed
actor-critic algorithm learns the control and disturbance feedback gains
from state and input data without requiring knowledge of the system
dynamics. Under the exact representation and data conditions of
Proposition~\ref{prop:data-recovery}, the data-based policy evaluation
is equivalent to its model-based counterpart. For policy iteration with exact policy evaluation, the inner value
matrices decrease monotonically, and the value matrices and control
gains converge uniformly under the stated Riccati solvability and
positive definiteness conditions. When the inner problem is solved
exactly at each step, the outer iteration converges locally under
the stated assumptions on the Riccati solution and the mixed
control--disturbance diffusion terms.
For approximate policy evaluation and finite inner iterations,
we prove that sufficiently small errors preserve local convergence
when the disturbance gain update errors tend to zero, and give an
asymptotic error bound when these errors remain bounded.
Extensions to infinite-horizon problems and systems
with random coefficients remain for future investigation.

\section*{Acknowledgment}

During the preparation of this manuscript, ChatGPT and Codex (OpenAI)
were used as auxiliary tools to assist in checking and refining technical
details of the mathematical arguments, generating numerical implementation
code for the proposed algorithm, and editing the language of Sections III--VII.
All AI-assisted content was independently reviewed and verified by the
authors, who take full responsibility for the mathematical content and
the final text.

\end{document}